\documentclass[12pt,reqno]{amsart}
\usepackage{graphicx}
\usepackage{verbatim}
\usepackage{textcomp}
\usepackage{amssymb}
\usepackage{cite}
\usepackage{amsmath}
\usepackage{latexsym}
\usepackage{amscd}
\usepackage{amsthm}
\usepackage{mathrsfs}
\usepackage{bm}
\usepackage{url}
\usepackage[colorlinks=true,linkcolor=blue,citecolor=blue,urlcolor=blue]{hyperref}
\usepackage[latin1]{inputenc}
\usepackage{enumitem}
\usepackage{pdfsync}
\usepackage{bookmark}
\usepackage{soul}
\usepackage{color,xcolor}
\usepackage{geometry}
\allowdisplaybreaks[4]
\newtheorem{thm}{Theorem}[section]

\newtheorem{lem}[thm]{Lemma}
\newtheorem{prop}[thm]{Proposition}

\theoremstyle{definition}

\theoremstyle{remark}
\newtheorem{rem}{Remark}
\numberwithin{equation}{section}
\makeatletter
\def\@adminfootnotes{%
  \let\@makefnmark\relax
  \let\@thefnmark\relax
  \@footnotetext{ Corresponding author.}%
  \ifx\@empty\@date\else
    \@footnotetext{\@setdate}\fi
  \ifx\@empty\@subjclass\else
    \@footnotetext{\@setsubjclass}\fi
  \ifx\@empty\@keywords\else
    \@footnotetext{\@setkeywords}\fi
  \ifx\@empty\thankses\else
    \@footnotetext{%
      \def\par{\let\par\@par}\@setthanks}%
  \fi
}
\makeatother
\newcommand{\affiliationfootnote}{%
\begingroup
\renewcommand{\thefootnote}{}
\footnotetext{%
\vspace{0.5em}

}
\endgroup
}
\begin{document}
\begin{sloppypar}
\title[fully nonlinear nonlocal operators]
{Radial symmetry and Liouville theorem for Schr\"odinger system involving the fully
nonlinear nonlocal operators}
\author{Yaqi Meng$^{1}$, Linfen Cao$^{2}$, Peibiao Zhao$^{1}$}

\maketitle
\renewenvironment{abstract}{
\par\noindent\textbf{Abstract}\quad
}{
\par\vspace{1em}
}
\begin{abstract}
In present paper investigates the qualitative properties of the following Schr\"odinger
system involving the fully nonlinear nonlocal operators
\begin{equation}\label{0}
\left\{
\begin{aligned}
F^{1}_{s_{1},m}u(x)+a_{1}u(x)=f(u(x),v(x)),\ \ \ &x\in\Omega,\\
F^{2}_{s_{2},m}v(x)+a_{2}v(x)=g(u(x),v(x)),\ \ \ \ &x\in\Omega,
\end{aligned}
\right.
\end{equation}
where $0<s_{i}<1\ (i=1,2)$ and mass $m>0$.
This paper establishes  key ingredients: the narrow region principle and the decay at
infinity for the fully nonlinear nonlocal operators. Then by using the direct method of moving
planes, we obtain the symmetry and monotonicity of the positive solutions of the system \eqref{0} when $\Omega$ is the whole space, the unit ball, or an unbounded parabolic domain. In addition, we establish a Liouville theorem when $\Omega$ is the upper half-space. \par
\end{abstract}


\affiliationfootnote
\section{Introduction}
Our main purpose of this paper is to study the following Schr\"odinger system
\begin{equation}\label{0.1}
\left\{
\begin{aligned}
F^{1}_{s_{1},m}u(x)+a_{1}u(x)=f(u(x),v(x)),\ \ \ &x\in\Omega,\\
F^{2}_{s_{2},m}v(x)+a_{2}v(x)=g(u(x),v(x)),\ \ \ \ &x\in\Omega,
\end{aligned}
\right.
\end{equation}
where mass $m>0$, $0<s_{i}<1$ and the assumptions imposed on $a_{i} \ (i=1,2)$ are given in
the statement of the theorem. The domain $\Omega$ can be the whole space $\mathbb{R}^{n}$, a
unit ball, an unbounded parabolic domain or the half-space $\mathbb{R}^{n}_{+}$, and the
conditions on $f$ and $g$ vary across different domains. $F^{i}_{s_{i},m}$ $(i=1,2)$
represent the same class of fully nonlinear nonlocal operators, which are defined as
\begin{equation}\label{0.2}
F^{i}_{s_{i},m}w(x)=C_iP.V.\int_{\mathbb{R}^{n}}
\frac{F_{i}(w(x)-w(y))}{|x-y|^{\frac{n}{2}+s_{i}}}\mathcal{K}_{\frac{n}{2}+s_{i}}(m|x-y|)
dy+m^{2s_{i}}w(x),
\end{equation}
 where $P.V.$ stands for the Cauchy principal value of the integral, $C_i=C_i(s_{i},n, m)\
 (i=1,2)$ are positive constants, and the function $\mathcal{K}_{\nu}$ denotes the modified
 Bessel function of the second kind with index $\nu>0$,
which is a positive real function and satisfies $\mathcal{K}^\prime_{\nu}(r)<0$ for all
$r>0$. Furthermore, there exists a large $R_{\infty}$ and two constants
$C_{\infty}>c_{\infty}>0$ such that
\begin{equation}\label{111}
\frac{c_\infty}{r^{\frac{1}{2}}e^{r}}\leq
\mathcal{K}_{\nu}(r)\leq\frac{C_\infty}{r^{\frac{1}{2}}e^{r}},
\end{equation}
for all $r>R_{\infty}$. For more properties of $\mathcal{K}_{\nu}$, see e.g.
\cite{DQW2021,GP20212}.

In order to guarantee the integrability of \eqref{0.2}, we assume that
$$w\in \mathcal{L}_{s_{i}}\cap C^{1,1}_{loc},$$
with
$$\mathcal{L}_{s_{i}}(\mathbb{R}^{n}):=\{w:\mathbb{R}^{n}\rightarrow \mathbb{R}\ |\
\int_{\mathbb{R}^{n}}\frac{F_{i}(1+|w(x)|)}{e^{|x|}(1+|x|^{\frac{n+1}{2}+s_{i}})}dx<\infty\},\
(i=1,2).$$\par
Throughout this paper, $F_{i}$ $(i=1,2)$ are locally Lipschitz continuous functions and
satisfy the following additional properties \par
$\bf{(F^{1}_{i})}$\ $F_{i}\in C(\mathbb{R})$, $F_{i}(-t)=-F_{i}(t)$ and $F_{i}(0)=0$;\par

$\bf{(F^{2}_{i})}$\ $F_{i}(t_{2})-F_{i}(t_{1})\geq B_{i}|t_{2}-t_{1}|^{\beta_{i}+1}$ for
some constants $B_{i}>0$, $\beta_{i}\geq0$ and all $t_{1},\ t_{2}\in\mathbb{R}$ with
$t_{2}\geq t_{1}\geq 0$;\par

$\bf{(F^{3}_{i})}$\ $C_{i}|t|^{\beta_{i}}\geq F_{i}'(t)\geq c_{i}|t|^{\beta_{i}}>0$ for some
constants $C_{i}\geq c_{i}>0$.\par

Note that $F^{i}_{s_{i},m}$ become the general pseudo-relativistic operator
$(-\triangle+m^{2})^{s_{i}}$
 when $F_{i}(\cdot)$ $(i=1,2)$ are identity mappings,  (refer to e.g.
 \cite{DQW2021,GP2021,VA2024,VA2022,VA2016,VA20242,GP2022,VA2023,FV2014,FV2015}). When
 $m\rightarrow0$, the general pseudo-relativistic operator $(-\triangle+m^{2})^{s_{i}}$
 becomes the well-known fractional Laplacian  $(-\triangle)^{s_{i}}$, a series of results on
 the fractional Laplacian can be found in \cite{LL2007, CLL2017, CW2021R, WY2021}.\par

Over the past few years, owing to the wide applications of nonlocal operators in various
fields, research interest in such operators has continued to rise. However, their
nonlocality has also brought many difficulties to the research. To overcome these
difficulties, Caffarelli and Silvestre \cite{LL2007} introduced an extended method to
transform non-local problems into higher-dimensional local problems. An alternative method
is to make use of the integral representation of solutions. The disadvantage of the
above-mentioned approaches is that one needs to impose certain restrictions on solutions to
the equations, so there exist cases where the two methods are inapplicable. Subsequently,
Chen et al. \cite{CLL2017} proposed the direct method of moving planes, which was applied to
equations involving nonlocal operators, such as the fractional Laplacian, the fractional
$p$-Laplacian and the fully nonlinear nonlocal operators. The direct method of moving planes
has been used to obtain the symmetry, monotonicity and non-existence properties of positive
solutions for equations and systems in a large number of papers (see e.g. \cite{CW2021R,
CLL2017, WY2021, CL2018, CL2022, CL2020, CL2019, CW2021, CFY2015, CF2022, CF2023, LZ2024}). \par

Y. Guo and S. Peng \cite{GP20212} considered the following single equation
$$F_{s,m}u(x)=f(u(x)),\ \ \mathrm{in}\ \Omega,$$
where $\Omega$ can be the whole space $\mathbb{R}^{n}$, the unit ball, a coercive epigraph
domain
or the half-space $\mathbb{R}^{n}_{+}$. In their paper, the function $F$ associated with the
operator $F_{s,m}$ \eqref{0.2} satisfies the following conditions\par
$\bf{(F^{1'}_{i})}$\ $F\in C(\mathbb{R})$, $F(-t)=-F(t)$ and $F(0)=0$;\par
$\bf{(F^{2'}_{i})}$\ $\exists\ a_{0}>0$ such that $F'(t)\geq a_{0}>0$, that is $F(t)$ is
strictly increasing;\par
$\bf{(F^{3'}_{i})}$\ $\exists\ a_{1}>0$ such that $F'(t)\leq a_{1}|t|^{p}$, where $p>2s-2$.
\par

The operator $F_{s,m}$ defined above is non-degenerate in the sense of assumption
$\bf{(F^{2'}_{i})}$. It is easy to observe that $F(t)=|t|^{p-2}t$ is degenerate when $p>2$,
while it becomes singular for $p<2$. In this case, $F'(t)=(p-1)|t|^{p-2}\geq0$, then as
$t\rightarrow 0$, we have
\begin{equation}\label{0.0}
F'(t)\rightarrow\left\{
\begin{aligned}
0,\ \ \ &\mbox{if}\ p>2,\\
\infty,\ \ \ &\mbox{if}\ 1<p<2.
\end{aligned}
\right.
\end{equation}
It implies that $F$ in \cite{GP20212} cannot be chosen as $F(t)=|t|^{p-2}t$ because of
condition $\bf{(F^{2'}_{i})}$.
Various maximum principles in \cite{GP20212} are all obtained based on the fact that
$F_{s,m}$ is a non-degenerate operator, whereas the operator $F_{s,m}$ considered in this
paper is degenerate or singular operator. Therefore, the maximum principles in
\cite{GP20212} are no longer applicable.
\par

 In \cite{MZ2022}, L. Ma and Z. Zhang considered the Schr\"{o}dinger system related to the
 fractional $p$-Laplacian. They obtained the symmetry and monotonicity of the positive
 solutions when $\Omega$ is the whole space $\mathbb{R}^{n}$, a unit ball and the unbounded parabolic domain, a Liouville theorems was obtained when $\Omega$ is the upper half-space
 $\mathbb{R}^{n}_{+}$. After that, X. Chen \cite{C2024} extended the results of
 \cite{MZ2022} to the Schr\"{o}dinger system related to the tempered fractional
 $p$-Laplacian $(-\triangle-\lambda)^{s}_{p}$ (refer to e.g. \cite{FCZ2025},
 \cite{FCZ2023}), which is defined by
 $$(-\triangle-\lambda)^{s}_{p}u(x)=C_{n,sp}P.V.\int_{\mathbb{R}^{n}}\frac{|u(x)-u(y)|^{p-2}
 (u(x)-u(y))}{e^{\lambda|x-y|}|x-y|^{n+sp}}dy,$$
 where $2<p<\infty$, $0<s<1$ and $\lambda$ is a sufficiently small positive constant. The
 radial symmetry and monotonicity of positive solutions to the system in $\mathbb{R}^{n}$
 and in a unit ball are obtained.
 \par

Collecting all the above information, few studies have addressed the quantitative properties
of solutions to systems involving fully nonlinear nonlocal operators. In this paper, we
study  properties of positive solutions to the Schr\"{o}dinger system \eqref{0.1} involving
the fully nonlinear nonlocal operators $F_{s,m}$. Very recently, the first author and the
second author \cite{CM2026} considered the radial symmetry of solutions to fully nonlinear
Choquard equations involving $F_{s,m}$. In this paper, we discuss properties of the
Schr\"{o}dinger system \eqref{0.1} by constructing the corresponding the narrow region
principle and the decay at infinity, which are necessary to apply the direct method of moving
planes.
\par

Throughout the paper, we always assume that
$$u\in \mathcal{L}_{s_{1}}\cap C^{1,1}_{loc}\cap C(\Omega)\ ,\ v\in \mathcal{L}_{s_{2}}\cap
C^{1,1}_{loc}\cap C(\Omega),$$
and
$$\ f,\ g\in C^{1}((0,+\infty)\times(0,+\infty),\mathbb{R}).$$\par

{\bf A symmetry result.} We first consider the Schr\"{o}dinger system \eqref{0.1} in the
whole space $\mathbb{R}^{n}$, and we have
\begin{thm}\label{thm1.1}
Let $u,v$ be a positive solution pair of
\begin{equation}\label{1-7}
\left\{
\begin{aligned}
F^{1}_{s_{1},m}u(x)+a_{1}u(x)=f(u(x),v(x)),\ \ \ &x\in\mathbb{R}^{n},\\
F^{2}_{s_{2},m}v(x)+a_{2}v(x)=g(u(x),v(x)),\ \ \ \ &x\in\mathbb{R}^{n},\\
\end{aligned}
\right.
\end{equation}
where $a_{i}>-m^{2s_{i}}\ (i=1,2)$. Suppose that $f$ and $g$ satisfy the following
hypotheses\\
 \textit{(i)} $\frac{\partial f}{\partial v}>0$ and $\frac{\partial g}{\partial u}>0$ for
 $\forall\ u,\ v>0$;\\
\textit{(ii)} $\frac{\partial f}{\partial u}$ is increasing with respect to $u$ as
$u\rightarrow0^{+}$ and $\frac{\partial g}{\partial v }$ is increasing with respect to $v$
as $v\rightarrow0^{+}$;\\
\textit{(iii)} $\frac{\partial f}{\partial u}\leq u^{r_{1}-1}v^{k_{1}}$ and $\frac{\partial
f}{\partial v }\leq u^{r_{1}}v^{k_{1}-1}$ as $(u,v)\rightarrow(0^{+},0^{+})$;\\
\textit{(iv)} $\frac{\partial g}{\partial u}\leq u^{r_{2}-1}v^{k_{2}}$ and $\frac{\partial
g}{\partial v }\leq u^{r_{2}}v^{k_{2}-1}$ as $(u,v)\rightarrow(0^{+},0^{+})$;\\
\textit{(v)} $u(x)\sim\frac{1}{|x|^{\tau_{1}}e^{\alpha m|x|}}$,
$v(x)\sim\frac{1}{|x|^{\tau_{2}}e^{\alpha m|x|}}$ for $|x|$ sufficiently large,\\
where $r_{i},\ k_{i}\geq1,\ \tau_{i}\ (i=1,2)$ and $\alpha$ satisfy
\begin{equation}\label{1-3}
\alpha(r_{i}+k_{i}-\beta_{i}-1)>4,\ \
\mathcal{A}_{i}<\min\{\mathcal{B}_{i},\mathcal{B}_{i}+(\tau_{1}-\tau_{2})\},\ i=1,2,
\end{equation}
here
\begin{equation}\label{1-111}
\mathcal{A}_{i}=\frac{1}{2}-\frac{n}{2}+s_{i}+\beta_{i}\tau_{i},\ \ \
\mathcal{B}_{i}=(r_{i}-1)\tau_{1}+k_{i}\tau_{2},\ \ \ i=1,2.
\end{equation}
Then $u$ and $v$ are radially symmetric and monotone decreasing about some point in
$\mathbb{R}^{n}$.
\end{thm}

%\begin{rem}
%When $F_{i}(t)=t$, $\beta_{i}=0,\ a_{i}=0,\ (i=1,2)$, \eqref{0.1} becomes
%\begin{equation*}
%\left\{
%\begin{aligned}
%(-\triangle+m^{2})^{s_{1}}u(x)=f(u(x),v(x)),\ \ \ \ \ \ x\in\Omega,\\
%(-\triangle+m^{2})^{s_{2}}v(x)=g(u(x),v(x)),\ \ \ \ \ \ x\in\Omega,
%\end{aligned}
%\right.
%\end{equation*}
%where $0<s_{i}<1\ (i=1,2)$, mass $m>0$, which was considered by X. Chen, G. Li and S. Bao
%in \cite{CL2022} . Theorem \ref{thm1.1} are in full agreements with their conclusions.
%\end{rem}

\begin{rem}
When $\Omega$ in \eqref{0.1} is a unit ball, assuming that both $u$ and $v$ are zero outside
$\Omega$, and $f$ and $g$ are Lipschitz continuous with respect to $u$ and $v$ satisfying
property \textit{(i)} in Theorem \ref{thm1.1}, it can be concluded that $u$ and $v$ are
radially symmetric about the origin and monotone decreasing.
\end{rem}
\begin{rem}
When $F_{i}(t)=t, a_{i}=0,\ (i=1,2)$, system \eqref{0.1} becomes the system involving
the pseudo-relativistic operator $(-\triangle+m^{2})^{s}$, which was considered by X. Chen, G. Li and S. Bao in \cite{CL2022}. Theorem \ref{thm1.1} are in full agreements with their conclusions.
\end{rem}

{\bf A monotonicity result.} Then we consider the Schr\"{o}dinger system \eqref{0.1} in an
unbounded parabolic domain $\Omega$
\begin{equation}\label{1-1-1}
\Omega:=\{x=(x',x_{n})\in\mathbb{R}^{n}\ |\ x_{n}>|x'|^{2},\ x'=(x_{1},
x_{2},\cdots,x_{n-1})\},
 \end{equation}
and the main result is as follows
\begin{thm}\label{thm1.4}
Let $u,v$ be a positive solution pair of
\begin{equation}\label{1-11}
\left\{
\begin{aligned}
F^{1}_{s_{1},m}u(x)+a_{1}(x')u(x)=f(u(x),v(x)),\ \ \ \ &x\in \Omega,\\
F^{2}_{s_{2},m}v(x)+a_{2}(x')v(x)=g(u(x),v(x)),\ \ \ \ \ &x\in \Omega,\\
u(x)=0,\ v(x)=0,\ \ \ \ \ \ \ \ \ \ \ \ \ \ \ \ \ \ \ \ \ \ \ \ \ \ \ \ &x\not\in \Omega,
\end{aligned}
\right.
\end{equation}
where $a_{i}(x')\ (i=1,2)$ are bounded from below in $\Omega$. Meanwhile, $f$ and $g$
satisfy the following properties\\
\textit{(i)} $f(u,v)$ and $g(u,v)$ are Lipschitz continuous with respect to $u$ and $v$;\\
\textit{(ii)}
\begin{equation}\label{1-5}
\frac{\partial f}{\partial v}>0,\ \ \
\frac{\partial g}{\partial u}>0\ \ \ \ \ \mathrm{for}\ \ \forall\ u,v\geq0.
\end{equation}
 Then $u$ and $v$ are strictly increasing with respect to the $x_{n}-$direction.
\end{thm}

{\bf A Liouville theorem.} Let
$$\mathbb{R}^{n}_{+}:=\{x=(x',x_{n})\ |\ x_{n}>0,\ x'=(x_{1},x_{2},\cdots,x_{n-1})\},$$
be the half-space, and we obtain the following result in $\mathbb{R}^{n}_{+}$
\begin{thm}\label{thm1.3}
Let $u,v$  be a nonnegative solution pair of
\begin{equation}\label{1-10}
\left\{
\begin{aligned}
F^{1}_{s_{1},m}u(x)+a_{1}(x')u(x)=f(u(x),v(x)),\ \ \ \ &x\in \mathbb{R}^{n}_{+},\\
F^{2}_{s_{2},m}v(x)+a_{2}(x')v(x)=g(u(x),v(x)),\ \ \ \ \ &x\in \mathbb{R}^{n}_{+},\\
u(x)=0,\ v(x)=0,\ \ \ \ \ \ \ \ \ \ \ \ \ \ \ \ \ \ \ \ \ \ \ \ \ \ \ \ &x\not\in
\mathbb{R}^{n}_{+},
\end{aligned}
\right.
\end{equation}
where $a_{i}(x')\ (i=1,2)$ are bounded from below in $\mathbb{R}^{n}_{+}$. Meanwhile, $f$
and $g$ satisfy properties \textit{(i)}, \textit{(ii)} in Theorem \ref{thm1.4} and
\begin{equation}\label{1-01}
f(0,0)=g(0,0)=0.
\end{equation}
 Suppose that
\begin{equation}\label{1-02}
\mathop{\underline{\lim}}_{|x|\rightarrow\infty}u(x)
=\mathop{\underline{\lim}}_{|x|\rightarrow\infty}v(x)=0,
\end{equation}
then
$$u(x)=v(x)\equiv0,\ x\in\mathbb{R}^{n}.$$
\end{thm}

\begin{rem}
The content discussed in this paper possesses a certain degree of generality, and it
implicitly includes two specific cases where $F_{i}(t)=t$ and $F_{i}(t)=|t|^{p-2}t$ as
define in $F^{i}_{s_{i},m}$ $(i=1,2)$. The validity of these two special cases is ensured by
$\bf{(F^{1}_{i})}-\bf{(F^{3}_{i})}$. As a result, Theorem \ref{thm1.1}$-$\ref{thm1.3} can
cover the outcomes of these two special cases.
\end{rem}
The paper is organized as follows. In section 2, we state and prove the narrow region
principle and the decay at infinity theorem for general systems when $F^{i}_{s_{i},m}$
$(i=1,2)$ are degenerate operators. Theorem \ref{thm1.1} is proved in section 3. Theorem
\ref{thm1.4} and Theorem \ref{thm1.3} are proved in section 4.\par
Throughout the paper, $C$ will denote positive constants which can be different from line to
line.

\section{Narrow region principle and decay at infinity}
In this section, we will prove two important maximum principles, namely the narrow region
principle and the decay at infinity theorem. Firstly, we introduce some notation commonly
used in the subsequent proofs.\par
Choosing an arbitrary direction as $x_{1}-$direction, let
$$T_{\lambda}:=\{x=(x_{1},\cdots,x_{n})\in\mathbb{R}^{n}\ |\ x_{1}=\lambda,\
\lambda\in\mathbb{R}\}$$
be the moving planes,
$$\Sigma_{\lambda}:=\{x\in\mathbb{R}^{n}\ |\ x_{1}<\lambda \}\ \mbox{and}\
\tilde{\Sigma}_{\lambda}:=\{x\in\mathbb{R}^{n}\ |\ x_{1}>\lambda\}$$
be the left region and right region of the plane $T_{\lambda}$ respectively, and
$$x^{\lambda}=(2\lambda-x_{1},\cdots,x_{n})$$
be the reflection of $x$ about the plane $T_{\lambda}$.
We define
$$u_{\lambda}(x)=u(x^{\lambda}),\ v_{\lambda}(x)=v(x^{\lambda}),$$
and
$$U_{\lambda}(x):=u_{\lambda}(x)-u(x),\ \ V_{\lambda}(x):=v_{\lambda}(x)-v(x).$$
It is obvious that $U_{\lambda}(x)$ and $V_{\lambda}(x)$ are antisymmetric functions, i.e.
they satisfy
$$U_{\lambda}(x^{\lambda})=-U_{\lambda}(x),\ \ V_{\lambda}(x^{\lambda})=-V_{\lambda}(x).$$

\begin{thm}(Narrow region principle)\label{thm1}
Let $\Omega$ be a bounded narrow region in $\Sigma_{\lambda}$, which is contained in $\{x|\
\lambda-\delta<x_{1}<\lambda\}$ with a small $\delta>0$. Assume that $u\in
\mathcal{L}_{s_{1}}(\mathbb{R}^{n})\cap C^{1,1}_{loc}(\Omega)$ and
$v\in\mathcal{L}_{s_{2}}(\mathbb{R}^{n})\cap C^{1,1}_{loc}(\Omega)$, $U_{\lambda}$,
$V_{\lambda}$ are lower semi-continuous functions on $\bar{\Omega}$, which satisfy
\begin{equation}\label{2.1}
\left\{
\begin{aligned}
F^{1}_{s_{1},m}u_{\lambda}(x)-F^{1}_{s_{1},m}u(x)+c_{11}(x)U_{\lambda}(x)
+c_{12}(x)V_{\lambda}(x)\geq0,\ \ \ \ \ \ \ \ \ \ &x\in\Omega,\\
F^{2}_{s_{2},m}v_{\lambda}(x)-F^{2}_{s_{2},m}v(x)+c_{21}(x)U_{\lambda}(x)
+c_{22}(x)V_{\lambda}(x)\geq0,\ \ \ \ \ \ \ \ \ \ \ &x\in\Omega,\\
U_{\lambda}(x)\geq0,\ V_{\lambda}(x)\geq0, \ \ \ \ \ \ \ \ \ \ \ \ \ \ \ \ \ \ \ \ \ \ \ \ \
\ \ \ \ \ \ \ \ \ \ \ \ \ \ \ \ \ \ \ \ \ \ \ \ \ \ \
&x\in\Sigma_{\lambda}\backslash\Omega,\\
U_{\lambda}(x^{\lambda})=-U_{\lambda}(x),\ V_{\lambda}(x^{\lambda})=-V_{\lambda}(x),\ \ \ \
\ \ \ \ \ \ \ \ \ \ \ \ \ \ \ \ \ \ \ \ \ \ \ \ \ \ \ \ \ \ &x\in\Sigma_{\lambda},
\end{aligned}
\right.
\end{equation}
where $c_{ij}(x)\ (i,j=1,2)$ are bounded from below in $\Omega$, and $c_{12}(x),\
c_{21}(x)<0$.
If there exists $y^{0},\ y^{1}\in\Sigma_{\lambda}$ such that $U_{\lambda}(y^{0})>0$ and
$V_{\lambda}(y^{1})>0$,
then for sufficiently small $\delta$,
\begin{equation}\label{2.2}
U_{\lambda}(x)\ , V_{\lambda}(x)\geq0\ ,\ x\in \Omega.
\end{equation}
(i)\ (Strong maximum principle) If $U_{\lambda}(x)=0$ or $V_{\lambda}(x)=0$ at some point in
$\Omega$, then
\begin{equation}\label{2.3}
U_{\lambda}(x)=V_{\lambda}(x)\equiv0,\ x\in\mathbb{R}^{n}.
\end{equation}
(ii)\ These conclusions hold for unbounded narrow region $\Omega$ if we further assume that
$$\mathop{\underline{\lim}}_{|x|\rightarrow\infty}U_{\lambda}(x),V_{\lambda}(x)\geq0.$$
\end{thm}

\begin{proof}
 Assume that \eqref{2.2} is violated. Without loss of generality, we assume that there
 exists $x^{0}\in\Omega$ such that
$$U_{\lambda}(x^{0})=\min_{\Omega}\ U_{\lambda}(x)=\min_{\Sigma_{\lambda}}\
U_{\lambda}(x)<0.$$\par
From the definition of the $F^{1}_{s_{1},m}$, we have
\begin{align}\label{2.44}
&F^{1}_{s_{1},m}u_{\lambda}(x^{0})-F^{1}_{s_{1},m}u(x^{0}) \nonumber\\
=&C_1P.V.\int_{\mathbb{R}^{n}}
F_{1}(u_{\lambda}(x^{0})-u_{\lambda}(y))
\frac{\mathcal{K}_{\frac{n}{2}+s_{1}}(m|x^{0}-y|)}{|x^{0}-y|^{\frac{n}{2}+s_{1}}}dy
+m^{2s_{1}}u_{\lambda}(x^{0}) \nonumber\\
&-C_1P.V.\int_{\mathbb{R}^{n}}
F_{1}(u(x^{0})-u(y))
\frac{\mathcal{K}_{\frac{n}{2}+s_{1}}(m|x^{0}-y|)}{|x^{0}-y|^{\frac{n}{2}+s_{1}}}dy
-m^{2s_{1}}u(x^{0}) \nonumber\\
=&C_1P.V.\int_{\mathbb{R}^{n}}
\big[F_{1}(u_{\lambda}(x^{0})-u_{\lambda}(y))-F_{1}(u(x^{0})-u(y))\big]
\frac{\mathcal{K}_{\frac{n}{2}+s_{1}}(m|x^{0}-y|)}{|x^{0}-y|^{\frac{n}{2}+s_{1}}}dy
+m^{2s_{1}}U_{\lambda}(x^{0})\nonumber\\
:=&I(x^{0})+m^{2s_{1}}U_{\lambda}(x^{0}).
\end{align}
The integral $I(x^{0})$ can be split as follows
\begin{align}\label{2.4}
I(x^{0})=&C_1P.V.\Big(\int_{\Sigma_{\lambda}}+\int_{\tilde{\Sigma}_{\lambda}}\Big)
\big[F_{1}(u_{\lambda}(x^{0})-u_{\lambda}(y))-F_{1}(u(x^{0})-u(y))\big]
\frac{\mathcal{K}_{\frac{n}{2}+s_{1}}(m|x^{0}-y|)}{|x^{0}-y|^{\frac{n}{2}+s_{1}}}
 dy\nonumber\\
=&C_1P.V.\int_{\Sigma_{\lambda}}
\big[F_{1}(u_{\lambda}(x^{0})-u_{\lambda}(y))-F_{1}(u(x^{0})-u(y))\big]
\frac{\mathcal{K}_{\frac{n}{2}+s_{1}}(m|x^{0}-y|) }{|x^{0}-y|^{\frac{n}{2}+s_{1}}}dy
\nonumber\\
&+C_1P.V.\int_{\Sigma_{\lambda}}
\big[F_{1}(u_{\lambda}(x^{0})-u(y))-F_{1}(u(x^{0})-u_{\lambda}(y))\big]
\frac{\mathcal{K}_{\frac{n}{2}+s_{1}}(m|x^{0}-y^{\lambda}|)}{|x^{0}-y^{\lambda}|^{\frac{n}{2}+s_{1}}}
dy\nonumber\\
=&C_1P.V. \int_{\Sigma_{\lambda}}
\big[F_{1}(u_{\lambda}(x^{0})-u_{\lambda}(y))-F_{1}(u(x^{0})-u(y))\big]\nonumber\\
&\times\Big(\frac{\mathcal{K}_{\frac{n}{2}+s_{1}}(m|x^{0}-y|)}{|x^{0}-y|^{\frac{n}{2}+s_{1}}}
-\frac{\mathcal{K}_{\frac{n}{2}+s_{1}}(m|x^{0}-y^{\lambda}|)}
{|x^{0}-y^{\lambda}|^{\frac{n}{2}+s_{1}}}\Big)dy \nonumber\\
&+C_1P.V.\int_{\Sigma_{\lambda}}\big[F_{1}(u_{\lambda}(x^{0})-u_{\lambda}(y))-F_{1}(u(x^{0})-u(y))
+F_{1}(u_{\lambda}(x^{0})-u(y))\nonumber\\
&-F_{1}(u(x^{0})-u_{\lambda}(y))\big]
\frac{\mathcal{K}_{\frac{n}{2}+s_{1}}(m|x^{0}-y^{\lambda}|)}
{|x^{0}-y^{\lambda}|^{\frac{n}{2}+s_{1}}}dy\nonumber\\
=&C_1P.V. \int_{\Sigma_{\lambda}}
\big[F_{1}(u_{\lambda}(x^{0})-u_{\lambda}(y))-F_{1}(u(x^{0})-u(y))\big]\nonumber\\
&\times\Big(\frac{\mathcal{K}_{\frac{n}{2}+s_{1}}(m|x^{0}-y|)}{|x^{0}-y|^{\frac{n}{2}+s_{1}}}
-\frac{\mathcal{K}_{\frac{n}{2}+s_{1}}(m|x^{0}-y^{\lambda}|)}
{|x^{0}-y^{\lambda}|^{\frac{n}{2}+s_{1}}}\Big)dy \nonumber\\
&+C_1U_{\lambda}(x^{0})P.V.\int_{\Sigma_{\lambda}}
[F'_{1}(\xi(y))+F'_{1}(\zeta(y))]\frac{\mathcal{K}_{\frac{n}{2}+s_{1}}(m|x^{0}-y^{\lambda}|)}
{|x^{0}-y^{\lambda}|^{\frac{n}{2}+s_{1}}}dy\nonumber\\
:=&I_{1}(x^{0})+I_{2}(x^{0}),
\end{align}
where $\xi(y)\in(u_{\lambda}(x^{0})-u_{\lambda}(y),\ u(x^{0})-u_{\lambda}(y))$,
$\zeta(y)\in(u_{\lambda}(x^{0})-u(y),\ u(x^{0})-u(y))$,
\begin{align}\label{2.444}
I_{1}(x^{0})=&C_1P.V. \int_{\Sigma_{\lambda}}
\big[F_{1}(u_{\lambda}(x^{0})-u_{\lambda}(y))-F_{1}(u(x^{0})-u(y))\big]\nonumber\\
&\times\Big(\frac{\mathcal{K}_{\frac{n}{2}+s_{1}}(m|x^{0}-y|)}{|x^{0}-y|^{\frac{n}{2}+s_{1}}}
-\frac{\mathcal{K}_{\frac{n}{2}+s_{1}}(m|x^{0}-y^{\lambda}|)}
{|x^{0}-y^{\lambda}|^{\frac{n}{2}+s_{1}}}\Big)dy,
\end{align}
\begin{equation}\label{2.4444}
I_{2}(x^{0})=C_1U_{\lambda}(x^{0})P.V.\int_{\Sigma_{\lambda}}
[F'_{1}(\xi(y))+F'_{1}(\zeta(y))]\frac{\mathcal{K}_{\frac{n}{2}+s_{1}}(m|x^{0}-y^{\lambda}|)}
{|x^{0}-y^{\lambda}|^{\frac{n}{2}+s_{1}}}dy.
\end{equation}
\par
It is obvious to get
%\begin{equation}
\begin{align}\label{2.10}
I_{2}(x^{0})\leq 0,
\end{align}
%\end{equation}
which is ensured by $\bf{(F^{3}_{i})}$ and the virtue of $\mathcal{K}_{\nu}$.\par
{\bf Estimate of $I_{1}(x^{0})$:} let $d_{x^{0}}=dist\{x^{0},T_{\lambda}\}$, then
$d_{x^{0}}=\lambda-x^{0}_{1}>0$, where $x^{0}_{1}$ denotes the first component of $x^{0}$.
By the mean value theorem and the virtue of $\mathcal{K}_{\nu}$, for any $y\in
\Sigma_{\lambda}$, we derive
\begin{equation}
\begin{aligned}\label{2.666}
0<&\frac{\mathcal{K}_{\frac{n}{2}+s_{1}}(m|x^{0}-y|)}{|x^{0}-y|^{\frac{n}{2}+s_{1}}}
-\frac{\mathcal{K}_{\frac{n}{2}+s_{1}}(m|x^{0}-y^{\lambda}|)}
{|x^{0}-y^{\lambda}|^{\frac{n}{2}+s_{1}}}\\
=&\frac{\big[(n+2s_{1})\mathcal{K}_{\frac{n}{2}+s_{1}}(m|x^{0}-\vartheta|)-2m|x^{0}
-\vartheta|\mathcal{K}_{\frac{n}{2}+s_{1}}'(m|x^{0}-\vartheta|)\big](\lambda-y_{1})}
{|x^{0}-\vartheta|^{\frac{n}{2}+s_{1}+2}}\times d_{x^{0}},
\end{aligned}
\end{equation}
where $\vartheta$ is a point on the line segment between $y$ and $y^{\lambda}$ and
$\vartheta\neq x^{0}$. Since
$$u_{\lambda}(x^{0})-u_{\lambda}(y)-(u(x^{0})-u(y))=(u_{\lambda}(x^{0})-u(x^{0}))-
(u_{\lambda}(y)-u(y))
=U_{\lambda}(x^{0})-U_{\lambda}(y)\leq0,$$
and $F_1$ is strictly increasing function, we have
\begin{equation}\label{2.66}F_{1}(u_{\lambda}(x^{0})-u_{\lambda}(y))-F_{1}(u(x^{0})-u(y))\leq0,\
y\in \Sigma_{\lambda},
\end{equation}
which is not identically zero in $\Sigma_{\lambda}$. Combining \eqref{2.666} and
\eqref{2.66} we have
\begin{equation}\label{2.6}
\begin{aligned}
0>&I_{1}(x^{0})=d_{x^{0}}C_1P.V.
\int_{\Sigma_{\lambda}}\big[F_{1}(u_{\lambda}(x^{0})-u_{\lambda}(y))-F_{1}(u(x^{0})-u(y))\big]\\
&\times\frac{\big[(n+2s_{1})\mathcal{K}_{\frac{n}{2}+s_{1}}(m|x^{0}-\vartheta|)-2m|x^{0}-\vartheta|
\mathcal{K}_{\frac{n}{2}+s_{1}}'(m|x^{0}-\vartheta|)\big](\lambda-y_{1})}
{|x^{0}-\vartheta|^{\frac{n}{2}+s_{1}+2}} dy\\
=&d_{x^{0}}J(x^{0}).
\end{aligned}
\end{equation}
Hence, we can conclude
\begin{equation}\label{2.7}
J(x^{0})<0.
\end{equation}\par
We claim that there exists a constant $A_{1}>0$ such that
\begin{equation}\label{2.8}
J(x^{0})\leq-\frac{A_{1}}{2}.
\end{equation}
If \eqref{2.8} is not true, then
$$J(x^{0})\rightarrow 0,\ \mathrm{as}\ d_{x^{0}}\rightarrow 0.$$
It is revealed that if $d_{x^{0}}\rightarrow 0$, then
$$F_{1}(u_{\lambda}(x^{0})-u_{\lambda}(y))-F_{1}(u(x^{0})-u(y))\rightarrow 0,\
y\in\Sigma_{\lambda}.$$
Using the monotonicity of $F_{1}$ and the continuity of $U_{\lambda}$, for any
$y\in\Sigma_{\lambda}$, we have
$$U_{\lambda}(x^{0})-U_{\lambda}(y)\rightarrow 0,\ \mathrm{as}\ d_{x^{0}}\rightarrow 0.$$
Note that $U_{\lambda}(x^{0})\rightarrow 0\ \mathrm{as}\ d_{x^{0}}\rightarrow 0$,
then we have
$$U_{\lambda}(y)\equiv0,\ y\in\Sigma_{\lambda},$$
which contradicts with the condition that there exists $y^{0}\in\Sigma_{\lambda}$ such that
$U_{\lambda}(y^{0})>0$. Thus, there exists a constant $A_{2}>0$ such that
$$J(x^{0})\rightarrow -A_{2},\ \mathrm{as}\ d_{x^{0}}\rightarrow 0.$$
 Applying the continuity of $J(x^{0})$ with respect to $x^{0}$, we can conclude that
 \eqref{2.8} holds.\par
Substituting \eqref{2.8} into \eqref{2.6}, it is easy to derive
\begin{equation}\label{2.9}
I_{1}(x^{0})\leq-\frac{A_{1}}{2}d_{x^{0}}.
\end{equation}
Then a combination of \eqref{2.4}, \eqref{2.10} and \eqref{2.9} yields that
\begin{equation}\label{2.11}
F^{1}_{s_{1},m}u_{\lambda}(x^{0})-F^{1}_{s_{1},m}u(x^{0})=I_{1}(x^{0})+I_{2}(x^{0})
+m^{2s_{1}}U_{\lambda}(x^{0})
\leq-Cd_{x^{0}}+m^{2s_{1}}U_{\lambda}(x^{0}).
\end{equation}
Notice that
$$\nabla U_{\lambda}(x^{0})=0,$$
so we have
$$0=U_{\lambda}(\hat{x})=U_{\lambda}(x^{0})+\nabla
U_{\lambda}(x^{0})(\hat{x}-x^{0})+o(|x^{0}-\hat{x}|),$$
where $\hat{x}=(\lambda,x^{0}_{2},\cdots,x^{0}_{n})\in T_{\lambda}$.
Then
\begin{equation}\label{2.14}
U_{\lambda}(x^{0})=o(1)d_{x^{0}},
\end{equation}
for sufficiently small $d_{x^{0}}$.\par
In terms of the assumptions imposed on $c_{11}(x)$ in Theorem \ref{thm1}, and combining
\eqref{2.1}, \eqref{2.11} and \eqref{2.14}, we can deduce that
\begin{equation}\label{2.12}
\begin{aligned}
0\leq&F^{1}_{s_{1},m}u_{\lambda}(x^{0})-F^{1}_{s_{1},m}u(x^{0})+c_{11}(x^{0})U_{\lambda}(x^{0})
+c_{12}(x^{0})V_{\lambda}(x^{0})\\
 \leq&-Cd_{x^{0}}+m^{2s_{1}}U_{\lambda}(x^{0})+c_{11}(x^{0})U_{\lambda}(x^{0})
 +c_{12}(x^{0})V_{\lambda}(x^{0})\\
 \leq&-Cd_{x^{0}}+c_{11}(x^{0})U_{\lambda}(x^{0})+c_{12}(x^{0})V_{\lambda}(x^{0})\\
 \leq&-Cd_{x^{0}}+Co(1)d_{x^{0}}+c_{12}(x^{0})V_{\lambda}(x^{0}),
\end{aligned}
\end{equation}
for small enough $d_{x^{0}}$. Then it follows from $c_{12}(x^{0})<0$ that
\begin{equation}\label{213}
 V_{\lambda}(x^{0})<0,\ \mathrm{as}\ d_{x^{0}}\rightarrow 0.
\end{equation}\par
  In terms of \eqref{213} and the lower semi-continuity of $V_{\lambda}$ on $\bar{\Omega}$
  imply that there exists $x^{1}\in\Omega$ such that
$$V_{\lambda}(x^{1})=\min_{\Omega}\ V_{\lambda}(x)=\min_{\Sigma_{\lambda}}\
V_{\lambda}(x)<0.$$
Similar to the \eqref{2.11} and \eqref{2.14}, we can deduce
\begin{equation}\label{2.13}
F^{2}_{s_{2},m}v_{\lambda}(x^{1})-F^{2}_{s_{2},m}v(x^{1})\leq-Cd_{x^{1}}
+m^{2s_{2}}V_{\lambda}(x^{1})
\end{equation}
and
\begin{equation}\label{2.15}
V_{\lambda}(x^{1})=o(1)d_{x^{1}},
\end{equation}
for sufficiently small $d_{x^{1}}$, where
$d_{x^{1}}:=dist\{x^{1},T_{\lambda}\}=\lambda-x^{1}_{1}$.\par
  In terms of the assumptions imposed on $c_{21}(x)$ and $c_{22}(x)$, combining the second
  inequality in \eqref{2.1}, \eqref{2.14}, \eqref{2.13} and \eqref{2.15}, we can conclude
  that
\begin{equation*}
\begin{aligned}
0\leq&F^{2}_{s_{2},m}v_{\lambda}(x^{1})-F^{2}_{s_{2},m}v(x^{1})+c_{21}(x^{1})U_{\lambda}(x^{1})
+c_{22}(x^{1})V_{\lambda}(x^{1})\\
 \leq&-Cd_{x^{1}}+m^{2s_{2}}V_{\lambda}(x^{1})+c_{21}(x^{1})U_{\lambda}(x^{0})
 +c_{22}(x^{1})V_{\lambda}(x^{1})\\
 \leq&-Cd_{x^{1}}+c_{21}(x^{1})U_{\lambda}(x^{0})+c_{22}(x^{1})V_{\lambda}(x^{1})\\
 \leq&-Cd_{x^{1}}+Co(1)d_{x^{0}}+Co(1)d_{x^{1}}\\
 <&0,
\end{aligned}
\end{equation*}
for sufficiently small $\delta$, which deduces a contradiction. Thus, \eqref{2.2} holds.\par
In order to prove \eqref{2.3}, we assume that there exists $\hat{x}\in\Sigma_{\lambda}$ such
that
$$U_{\lambda}(\hat{x})=\min_{\Sigma_{\lambda}}\ U_{\lambda}(x)=0.$$
We want to prove that
\begin{equation}\label{2-15}
U_{\lambda}(x)\equiv0,\ \ x\in\Sigma_{\lambda}.
\end{equation}
If not, according to \eqref{2.44}, \eqref{2.4}, \eqref{2.444} and \eqref{2.11}, we have
\begin{equation}\label{2.16}
\begin{aligned}
F^{1}_{s_{1},m}u_{\lambda}(\hat{x})-F^{1}_{s_{1},m}u(\hat{x})
=&I_1(\hat{x})+I_2(\hat{x})+m^{2s_{1}}U_{\lambda}(\hat{x})= I_1(\hat{x})\\
=&C_1P.V.\int_{\Sigma_{\lambda}}\big[F_{1}(u_{\lambda}(\hat{x})-u_{\lambda}(y))-F_{1}(u(\hat{x})-u(y))\big]\\
&\times\Big(\frac{\mathcal{K}_{\frac{n}{2}+s_{1}}(m|\hat{x}-y|)}{|\hat{x}-y|^{\frac{n}{2}+s_{1}}}-
\frac{\mathcal{K}_{\frac{n}{2}+s_{1}}(m|\hat{x}-y^{\lambda}|)}
{|\hat{x}-y^{\lambda}|^{\frac{n}{2}+s_{1}}}\Big)
dy<0.
\end{aligned}
\end{equation}
Combining the first inequality in \eqref{2.1} and \eqref{2.16}, we have
\begin{equation*}
\begin{aligned}
0\leq&F^{1}_{s_{1},m}u_{\lambda}(\hat{x})-F^{1}_{s_{1},m}u(\hat{x})
+c_{11}(\hat{x})U_{\lambda}(\hat{x})+c_{12}(\hat{x})V_{\lambda}(\hat{x})\\
=&F^{1}_{s_{1},m}u_{\lambda}(\hat{x})-F^{1}_{s_{1},m}u(\hat{x})+c_{12}(\hat{x})V_{\lambda}(\hat{x})\\
<&c_{12}(\hat{x})V_{\lambda}(\hat{x}).
\end{aligned}
\end{equation*}
Given that $c_{12}(\hat{x})<0$, which implies
$$V_{\lambda}(\hat{x})<0.$$
 This is a contradiction with \eqref{2.2}. Thus, \eqref{2-15} holds. It follows from the
 antisymmetry of $U_{\lambda}$ that
\begin{equation}\label{2.17}
U_{\lambda}(x)\equiv0,\ x\in\mathbb{R}^{n}.
\end{equation}
Again from the first inequality in \eqref{2.1}, for any $x\in\Omega$ we deduce that
$$V_{\lambda}(x)\leq0,\ x\in\Omega,$$
which combined with \eqref{2.2} give us
\begin{equation}\label{2-1}
V_{\lambda}(x)\equiv0,\ x\in\Omega.
\end{equation}
It remains to be proved
\begin{equation}\label{2-2}
V_{\lambda}(x)\equiv0,\ x\in\Sigma_{\lambda}\backslash\Omega.
\end{equation}
If not, the same argument as \eqref{2.16} deduce that
\begin{equation*}
\begin{aligned}
&F^{2}_{s_{2},m}v_{\lambda}(x)-F^{2}_{s_{2},m}v(x)+c_{21}(x)U_{\lambda}(x)+c_{22}(x)V_{\lambda}(x)\\
=&F^{2}_{s_{2},m}v_{\lambda}(x)-F^{2}_{s_{2},m}v(x)\\
<&0,
\end{aligned}
\end{equation*}
for $x\in\Omega$, which is contradictive with the second inequality in \eqref{2.1}. Thus,
\eqref{2-2} holds.\par
Combining \eqref{2-1} and \eqref{2-2}, we have
\begin{equation}\label{2-3}
V_{\lambda}(x)\equiv0,\ x\in\Sigma_{\lambda}.
\end{equation}
 A combination of \eqref{2-3} and the antisymmetry of $V_{\lambda}(x)$ yields that
 $$V_{\lambda}(x)\equiv0,\ x\in\mathbb{R}^{n}.$$\par
 If $V_{\lambda}(x)=0$ at some point in $\Omega$, it can be shown by a similar method that
 $U_{\lambda}$ and $V_{\lambda}$ are identical to zero in $\mathbb{R}^{n}$.\par
 If $\Omega$ is an unbounded narrow region, then under the condition
 $$\mathop{\underline{\lim}}_{|x|\rightarrow\infty}U_{\lambda}(x),V_{\lambda}(x)\geq0,$$
the negative minimum of $U_{\lambda}$ and $V_{\lambda}$ must be attained at some point, and
similar to the above arguments, we can deduce all the same conclusions.\par
This completes the proof of Theorem \ref{thm1}.
\end{proof}

For the proof of decay at infinity, we need the following lemma in \cite{WCN2021}.
\begin{lem}(\cite{WCN2021})\label{lem1.1}
For $F_{i}(t)$ satisfies $\bf{(F^{1}_{i})}-\bf{(F^{3}_{i})}$, $(i=1,2)$, it follows from the
mean value theorem that
$$F_{i}(t_{2})-F_{i}(t_{1})=F_{i}'(\xi)(t_{2}-t_{1}).$$
Then there exists a positive constant $c_{0}$ such that
$$|\xi|\geq c_{0}\max\{|t_{1}|,\ |t_{2}|\}.$$
\end{lem}

Now we establish and prove the decay at infinity theorem for general system of the fully
nonlinear nonlocal operators, which is of great significance in the proof of main results.

\begin{thm}(Decay at infinity)\label{thm2}
 Let $\Omega$ be an unbounded region in $\Sigma_{\lambda}$. Assume that $u\in
 \mathcal{L}_{s_{1}}(\mathbb{R}^{n})\cap C^{1,1}_{loc}(\Omega)$ and
 $v\in\mathcal{L}_{s_{2}}(\mathbb{R}^{n})\cap C^{1,1}_{loc}(\Omega)$, $U_{\lambda}$,
 $V_{\lambda}$ are lower semi-continuous functions on $\bar{\Omega}$, which satisfy the
 condition \textit{(v)} in Theorem \ref{thm1.1} and
\begin{equation}\label{3.1}
\left\{
\begin{aligned}
F^{1}_{s_{1},m}u_{\lambda}(x)-F^{1}_{s_{1},m}u(x)+c_{11}(x)U_{\lambda}(x)
+c_{12}(x)V_{\lambda}(x)\geq0,\ \ \ \ \ \ \ \ \ &x\in\Omega,\\
F^{2}_{s_{2},m}v_{\lambda}(x)-F^{2}_{s_{2},m}v(x)+c_{21}(x)U_{\lambda}(x)
+c_{22}(x)V_{\lambda}(x)\geq0,\ \ \ \ \ \ \ \ \ \ &x\in\Omega,\\
U_{\lambda}(x)\geq0,\ V_{\lambda}(x)\geq0, \ \ \ \ \ \ \ \ \ \ \ \ \ \ \ \ \ \ \ \ \ \ \ \ \
\ \ \ \ \ \ \ \ \ \ \ \ \ \ \ \ \ \ \ \ \ \ \ \ \ \ &x\in\Sigma_{\lambda}\backslash\Omega,\\
U_{\lambda}(x^{\lambda})=-U_{\lambda}(x),\ V_{\lambda}(x^{\lambda})=-V_{\lambda}(x),\ \ \ \
\ \ \ \ \ \ \ \ \ \ \ \ \ \ \ \ \ \ \ \ \ \ \ \ \ \ \ \ \ &x\in\Sigma_{\lambda},
\end{aligned}
\right.
\end{equation}
where $c_{ij}(x)$ ($i,j=1,2$) are bounded from below in $\Omega$. Besides, they satisfy the
following assumptions
\begin{equation}\label{3.22}
\liminf_{x\in\Sigma_{\lambda},|x|\rightarrow+\infty}(c_{ii}(x)+m^{2s_{i}})\geq0,\ \ i=1,2,
\end{equation}
and
\begin{equation}\label{3.2}
0>c_{12}(x)\sim \frac{1}{|x|^{\mathcal{B}_{1}+(\tau_{1}-\tau_{2})}e^{\alpha
m(r_{1}+k_{1}-1)|x|}}
,\
0>c_{21}(x)\sim \frac{1}{|x|^{\mathcal{B}_{2}}e^{\alpha m(r_{2}+k_{2}-1)|x|}},
\end{equation}
where $\tau_{i},\ \mathcal{B}_{i}\ (i=1,2)$ and $\alpha$ are given in Theorem \ref{thm1.1}.
Then there exists a constant $R_{0}>0$ such that if
\begin{equation*}
U_{\lambda}(x^{0})=\underset{\Omega}{\min}\ U_{\lambda}(x)<0,\ \
V_{\lambda}(x^{1})=\underset{\Omega}{\min}\ V_{\lambda}(x)<0,
\end{equation*}
then
\begin{equation}\label{3.3}
|x^{0}|\leq R_{0}\ \ \mathrm{or}\ \ |x^{1}|\leq R_{0}.
\end{equation}
\end{thm}

\begin{proof}
The method of proof by contradiction is used to prove. If \eqref{3.3} is violated, then by
the assumptions, we have
\begin{equation*}
U_{\lambda}(x^{0})=\underset{\Omega}{\min}\ U_{\lambda}(x)<0.
\end{equation*}
According to \eqref{2.44}, \eqref{2.4} and \eqref{2.9}, we have
\begin{equation}\label{3.4}
F^{1}_{s_{1},m}u_{\lambda}(x^{0})-F^{1}_{s_{1},m}u(x^{0})=I_1(x^{0})+I_2(x^{0})+m^{2s_{1}}U_{\lambda}(x^{0})
\leq I_2(x^{0})+m^{2s_{1}}U_{\lambda}(x^{0}).
\end{equation}
{\bf Estimate of $I_{2}(x^{0})$:} From \eqref{2.4444}, we have
\begin{equation}\label{3-001}
I_2(x^{0})=C_{1}U_{\lambda}(x^{0})P.V.\int_{\Sigma_{\lambda}}\big[F_{1}'(\xi(y))+F_{1}'(\zeta(y))\big]
\frac{\mathcal{K}_{\frac{n}{2}+s_{1}}(m|x^{0}-y^{\lambda}|)}
{|x^{0}-y^{\lambda}|^{\frac{n}{2}+s_{1}}}dy,
\end{equation}
where $\xi(y)\in(u_{\lambda}(x^{0})-u_{\lambda}(y),\ u(x^{0})-u_{\lambda}(y))$,
$\zeta(y)\in(u_{\lambda}(x^{0})-u(y),\ u(x^{0})-u(y))$.

For sufficiently large $A$, let
$\bar{x}=(x_{1}^{0}+(A+2)|x^{0}|,x_{2}^{0},\cdots,x_{n}^{0})$, we have
$B_{|x^{0}|}(\bar{x})\subset\tilde{\Sigma}_{\lambda}$
for fixed $\lambda$. Moreover, the $A$ guarantees that
\begin{equation}\label{3.5}
u(y)\leq\frac{C}{A^{\tau_{1}}|x^{0}|^{\tau_{1}}e^{\alpha
A|x^{0}|}}\leq\frac{c}{|x^{0}|^{\tau_{1}}e^{\alpha |x^{0}|}}\leq u(x^{0}),
\end{equation}
for any $y\in B_{|x^{0}|}(\bar{x})$ by \textit{(v)} in Theorem \ref{thm1.1}. It is noted
that for any $y\in B_{|x^{0}|}(\bar{x})$, we have
$$|x^{0}-y|=|x^{0}-\bar{x}+\bar{x}-y|\leq|x^{0}-\bar{x}|+|\bar{x}-y|\leq(A+3)|x^{0}|\leq4A|x^{0}|,$$
 and
 $$\frac{\mathcal{K}_{\frac{n}{2}+s_{1}}(m|x^{0}-y|)}{|x^{0}-y|^{\frac{n}{2}+s_{1}}}\geq
\frac{\mathcal{K}_{\frac{n}{2}+s_{1}}(4mA|x^{0}|)}{(4A|x^{0}|)^{\frac{n}{2}+s_{1}}},$$
 which is guaranteed by the fact that $\mathcal{K}_{\nu}$ is a decreasing function. If
 $|x^{0}|>\frac{R_{\infty}}{4mA}$ with sufficiently large $R_{\infty}$, then
$$\frac{\mathcal{K}_{\frac{n}{2}+s_{1}}(4mA|x^{0}|)}{(4A|x^{0}|)^{\frac{n}{2}+s_{1}}}\geq
\frac{c_{\infty}}{(4mA|x^{0}|)^{\frac{1}{2}}e^{4mA|x^{0}|}(4A|x^{0}|)^{\frac{n}{2}+s_{1}}}
=\frac{c_{\infty}}{m^{\frac{1}{2}}(4A|x^{0}|)^{\frac{1}{2}+\frac{n}{2}+s_{1}}e^{4mA|x^{0}|}},$$
which is ensured by \eqref{111}.
\par
Combining $\bf{(F^{3}_{i})}$ and Lemma \ref{lem1.1}, one has
\begin{equation}\label{3-0001}
F_{1}'(\xi(y))\geq c_{1}|\xi(y)|^{\beta_{1}}
\geq c_{1}c_{0}^{\beta_{1}}|u(x^{0})-u_{\lambda}(y)|^{\beta_{1}}.
\end{equation}
 A combination of \eqref{3-001}, \eqref{3.5} and \eqref{3-0001} yields that
%\begin{equation}\label{3-01}
\begin{align}\label{3-01}
I_2(x^{0})=&C_{1}U_{\lambda}(x^{0})P.V.\int_{\Sigma_{\lambda}}\big[F_{1}'(\xi(y))+F_{1}'(\zeta(y))\big]
\frac{\mathcal{K}_{\frac{n}{2}+s_{1}}(m|x^{0}-y^{\lambda}|)}
{|x^{0}-y^{\lambda}|^{\frac{n}{2}+s_{1}}}dy\nonumber\\
\leq&C_{1}U_{\lambda}(x^{0})P.V.\int_{\Sigma_{\lambda}}F_{1}'(\xi(y))
\frac{\mathcal{K}_{\frac{n}{2}+s_{1}}(m|x^{0}-y^{\lambda}|)
 }{|x^{0}-y^{\lambda}|^{\frac{n}{2}+s_{1}}}dy\nonumber\\
\leq&C_{1}c_{1}c_{0}^{\beta_{1}}U_{\lambda}(x^{0})\int_{\Sigma_{\lambda}}
|u(x^{0})-u_{\lambda}(y)|^{\beta_{1}}\frac{\mathcal{K}_{\frac{n}{2}+s_{1}}(m|x^{0}-y^{\lambda}|)
 }{|x^{0}-y^{\lambda}|^{\frac{n}{2}+s_{1}}}dy\nonumber\\
=&C_{1}c_{1}c_{0}^{\beta_{1}}U_{\lambda}(x^{0})\int_{\tilde{\Sigma}_{\lambda}}
|u(x^{0})-u(y)|^{\beta_{1}}
\frac{\mathcal{K}_{\frac{n}{2}+s_{1}}(m|x^{0}-y|)}{|x^{0}-y|^{\frac{n}{2}+s_{1}}}dy\nonumber\\
\leq&C_{1}c_{1}c_{0}^{\beta_{1}}U_{\lambda}(x^{0})\int_{B_{|x^{0}|}(\bar{x})}
|u(x^{0})-u(y)|^{\beta_{1}}
\frac{\mathcal{K}_{\frac{n}{2}+s_{1}}(m|x^{0}-y|)}{|x^{0}-y|^{\frac{n}{2}+s_{1}}}dy\nonumber\\
\leq&C_{1}c_{1}c_{0}^{\beta_{1}}U_{\lambda}(x^{0})\int_{B_{|x^{0}|}(\bar{x})}
\big[u(x^{0})-\frac{C}{A^{\tau_{1}}}u(x^{0})\big]^{\beta_{1}}
\frac{\mathcal{K}_{\frac{n}{2}+s_{1}}(m|x^{0}-y|)}{|x^{0}-y|^{\frac{n}{2}+s_{1}}}dy\nonumber\\
\leq&CU_{\lambda}(x^{0})\int_{B_{|x^{0}|}(\bar{x})}|u(x^{0})|^{\beta_{1}}\frac{c_{\infty}}
{m^{\frac{1}{2}}(4A|x^{0}|)^{\frac{1}{2}+\frac{n}{2}+s_{1}}e^{4mA|x^{0}|}} dy\nonumber\\
\leq&\frac{CU_{\lambda}(x^{0})}{|x^{0}|^{\frac{1}{2}-\frac{n}{2}+s_{1}+\beta_{1}\tau_{1}}
e^{(4+\alpha\beta_{1})m|x^{0}|}}\nonumber\\
:=&\frac{CU_{\lambda}(x^{0})}{|x^{0}|^{\mathcal{A}_{1}}
e^{(4+\alpha\beta_{1})m|x^{0}|}},
\end{align}
%\end{equation}
which is ensured by \textit{(v)} in Theorem \ref{thm1.1}. Substituting \eqref{3-01} into
\eqref{3.4}, it is easy to derive
\begin{equation}\label{3.6}
F^{1}_{s_{1},m}u_{\lambda}(x^{0})-F^{1}_{s_{1},m}u(x^{0})\leq\frac{CU_{\lambda}(x^{0})}
{|x^{0}|^{\mathcal{A}_{1}}
e^{(4+\alpha\beta_{1}) m|x^{0}|}}+m^{2s_{1}}U_{\lambda}(x^{0}).
\end{equation}
Applying the first inequality in \eqref{3.1} and the assumptions of $c_{11}(x)$
\eqref{3.22}, we derive
\begin{equation}\label{3.7}
\begin{aligned}
0\leq&F^{1}_{s_{1},m}u_{\lambda}(x^{0})-F^{1}_{s_{1},m}u(x^{0})+c_{11}(x^{0})U_{\lambda}(x^{0})
+c_{12}(x^{0})V_{\lambda}(x^{0})\\
\leq&\frac{CU_{\lambda}(x^{0})}{|x^{0}|^{\mathcal{A}_{1}}
e^{(4+\alpha\beta_{1})m|x^{0}|}}+c_{12}(x^{0})V_{\lambda}(x^{0}).
\end{aligned}
\end{equation}
Then it follows from $c_{12}(x)<0$ and \eqref{3.7} that
\begin{equation}\label{308}
V_{\lambda}(x^{0})<0\ \mathrm{and}\
U_{\lambda}(x^{0})\geq-Cc_{12}(x^{0})|x^{0}|^{\mathcal{A}_{1}}
e^{(4+\alpha\beta_{1})m|x^{0}|}V_{\lambda}(x^{0}).
\end{equation}\par
In terms of \eqref{308} and the lower semi-continuity
of $V_{\lambda}$ on $\bar{\Omega}$ imply that there exists $x^{1}\in\Omega$ such that
$$V_{\lambda}(x^{1})=\min_{\Omega}\ V_{\lambda}(x)=\min_{\Sigma_{\lambda}}\
V_{\lambda}(x)<0.$$
 By proceeding similarly as \eqref{3.6}, we can obtain
\begin{equation}\label{3.8}
\begin{aligned}
F^{2}_{s_{2},m}v_{\lambda}(x^{1})-F^{2}_{s_{2},m}v(x^{1})\leq&\frac{CV_{\lambda}(x^{1})}
{|x^{1}|^{\frac{1}{2}-\frac{n}{2}+s_{2}+\beta_{2}\tau_{2}}
e^{(4+\alpha\beta_{2})m|x^{1}|}}+m^{2s_{2}}V_{\lambda}(x^{1})\\
:=&\frac{CV_{\lambda}(x^{1})}{|x^{1}|^{\mathcal{A}_{2}}
e^{(4+\alpha\beta_{2})m|x^{1}|}}+m^{2s_{2}}V_{\lambda}(x^{1}),
\end{aligned}
\end{equation}
for sufficiently large $|x^{1}|$. \par
Finally, utilizing the second inequality in \eqref{3.1}, \eqref{308}, \eqref{3.8} and the
assumption on $c_{ij}(x)\ (i,j=1,2)$, we have
\begin{align}
0\leq&F^{2}_{s_{2},m}v_{\lambda}(x^{1})-F^{2}_{s_{2},m}v(x^{1})+c_{21}(x^{1})U_{\lambda}(x^{1})
+c_{22}(x^{1})V_{\lambda}(x^{1})\nonumber\\
\leq&\frac{CV_{\lambda}(x^{1})}{|x^{1}|^{\mathcal{A}_{2}}
e^{(4+\alpha\beta_{2})m|x^{1}|}}+(m^{2s_{2}}+c_{22}(x^{1}))V_{\lambda}(x^{1})+c_{21}(x^{1})U_{\lambda}(x^{1})\nonumber\\
\leq&\frac{CV_{\lambda}(x^{1})}{|x^{1}|^{\mathcal{A}_{2}}
e^{(4+\alpha\beta_{2})m|x^{1}|}}+c_{21}(x^{1})U_{\lambda}(x^{0})\nonumber\\
\leq&\frac{CV_{\lambda}(x^{1})}{|x^{1}|^{\mathcal{A}_{2}}
e^{(4+\alpha\beta_{2})m|x^{1}|}}-Cc_{21}(x^{1})c_{12}(x^{0})
|x^{0}|^{\mathcal{A}_{1}}
e^{(4+\alpha\beta_{1})m|x^{0}|}V_{\lambda}(x^{0})\nonumber\\
\leq&\frac{CV_{\lambda}(x^{1})}{|x^{1}|^{\mathcal{A}_{2}}
e^{(4+\alpha\beta_{2})m|x^{1}|}}-Cc_{21}(x^{1})c_{12}(x^{0})
|x^{0}|^{\mathcal{A}_{1}}
e^{(4+\alpha\beta_{1})m|x^{0}|}V_{\lambda}(x^{1})\nonumber\\
=&\frac{CV_{\lambda}(x^{1})}{|x^{1}|^{\mathcal{A}_{2}}
e^{(4+\alpha\beta_{2})m|x^{1}|}}\Big(1-Cc_{21}(x^{1})
|x^{1}|^{\mathcal{A}_{2}}
e^{(4+\alpha\beta_{2})m|x^{1}|} c_{12}(x^{0})|x^{0}|^{\mathcal{A}_{1}}
e^{(4+\alpha\beta_{1})m|x^{0}|}\Big)\nonumber\\
<&0,
\end{align}
%\end{equation}
for sufficiently large $|x^{0}|$ and $|x^{1}|$, which is ensured by \eqref{1-3},
\eqref{1-111} and \eqref{3.2}. Clearly this is a contradiction. Hence, \eqref{3.3} must be
valid.\par
The proof of Theorem \ref{thm2} is completed.
\end{proof}

\section{Radial symmetry of positive solutions}
In this section, as an application of the narrow region principle, the decay at infinity
established in Section 2 and the direct method of moving planes, we will prove the radial
symmetry and monotonicity of positive solutions to system \eqref{0.1} in the whole space
$\mathbb{R}^{n}$, which is Theorem \ref{thm1.1}.\par
\begin{proof}
Choosing an arbitrary direction to be the $x_{1}-$direction, we divide the proof into two
steps.\par
\textit{\bf{Step 1}.} In this step, start moving the plane $T_{\lambda}$ from $-\infty$ to
the right along the $x_{1}-$direction. We will show that for sufficiently negative
$\lambda$,
\begin{equation}\label{4.1}
U_{\lambda}(x),\ V_{\lambda}(x)\geq0,\ \ x\in\Sigma_{\lambda}.
\end{equation}\par
If \eqref{4.1} is violated, without loss of generality, we assume that there exists
$x^{0}\in\Sigma_{\lambda}$ such that
$$U_{\lambda}(x^{0})=\min_{\Sigma_{\lambda}}\ U_{\lambda}(x)<0.$$
By proceeding similarly as \eqref{3.6}, we have
\begin{equation}\label{4.2}
\begin{aligned}
&F^{1}_{s_{1},m}u_{\lambda}(x^{0})-F^{1}_{s_{1},m}u(x^{0})
\leq\frac{CU_{\lambda}(x^{0})}
{|x^{0}|^{\mathcal{A}_{1}}
e^{(4+\alpha\beta_{1})m|x^{0}|}}+m^{2s_{1}}U_{\lambda}(x^{0}).
\end{aligned}
\end{equation}
Next we want to show that
\begin{equation}\label{4.3}
V_{\lambda}(x^{0})<0.
\end{equation}\par
If \eqref{4.3} is not true, from $a_{1}>-m^{2s_{1}}$, the mean value theorem and
\textit{(i)}-\textit{(v)} in Theorem \ref{thm1.1}, we have
%\begin{equation}
\begin{align}\label{4.4}
F^{1}_{s_{1},m}u_{\lambda}(x^{0})-F^{1}_{s_{1},m}u(x^{0})
=&f(u_{\lambda}(x^{0}),v_{\lambda}(x^{0}))-f(u(x^{0}),v(x^{0}))-a_{1}U_{\lambda}(x^{0})\nonumber\\
\geq&f(u_{\lambda}(x^{0}),v(x^{0}))-f(u(x^{0}),v(x^{0}))-a_{1}U_{\lambda}(x^{0})\nonumber\\
=&\frac{\partial f}{\partial
u}(\xi_{1},v(x^{0}))U_{\lambda}(x^{0})-a_{1}U_{\lambda}(x^{0})\nonumber\\
\geq&\frac{\partial f}{\partial
u}(u(x^{0}),v(x^{0}))U_{\lambda}(x^{0})+m^{2s_{1}}U_{\lambda}(x^{0})\nonumber\\
\geq&u^{r_{1}-1}(x^{0})v^{k_{1}}(x^{0})U_{\lambda}(x^{0})+m^{2s_{1}}U_{\lambda}(x^{0})\nonumber\\
\geq&\frac{CU_{\lambda}(x^{0})}{|x^{0}|^{(r_{1}-1)\tau_{1}+k_{1}\tau_{2}}e^{\alpha
m(r_{1}+k_{1}-1)|x^{0}|}}+m^{2s_{1}}U_{\lambda}(x^{0})\nonumber\\
:=&\frac{CU_{\lambda}(x^{0})}{|x^{0}|^{\mathcal{B}_{1}}e^{\alpha
m(r_{1}+k_{1}-1)|x^{0}|}}+m^{2s_{1}}U_{\lambda}(x^{0}),\nonumber\\
\end{align}
%\end{equation}
for sufficiently negative $\lambda$, where $\xi_{1}\in(u_{\lambda}(x^{0}),\ u(x^{0}))$. Note
that \eqref{4.4} contradicts with \eqref{4.2}, which is guaranteed by \eqref{1-3} and
\eqref{1-111}. Thus, \eqref{4.3} holds.\par
In terms of \eqref{4.3} and the lower semi-continuity of $V_{\lambda}$, we can conclude that
there exists $x^{1}\in\Sigma_{\lambda}$ such that
$$V_{\lambda}(x^{1})=\min_{\Sigma_{\lambda}}\ V_{\lambda}(x)<0.$$
Similarly, we can prove
\begin{equation*}
U_{\lambda}(x^{1})<0.
\end{equation*}\par
Thus, in terms of the above estimates, \textit{(ii)},\ \textit{(iii)} in Theorem
\ref{thm1.1} and the mean value theorem, we derive
\begin{equation}\label{4.7}
\begin{aligned}
&F^{1}_{s_{1},m}u_{\lambda}(x^{0})-F^{1}_{s_{1},m}u(x^{0})\\
=&f(u_{\lambda}(x^{0}),v_{\lambda}(x^{0}))-f(u(x^{0}),v(x^{0}))-a_{1}U_{\lambda}(x^{0})\\
=&f(u_{\lambda}(x^{0}),v_{\lambda}(x^{0}))-f(u_{\lambda}(x^{0}),v(x^{0}))
+f(u_{\lambda}(x^{0}),v(x^{0}))-f(u(x^{0}),v(x^{0}))-a_{1}U_{\lambda}(x^{0})\\
=&\big(\frac{\partial f}{\partial
u}(\xi_{1},v(x^{0}))-a_{1}\big)U_{\lambda}(x^{0})+\frac{\partial f}{\partial
v}(u_{\lambda}(x^{0}),\eta_{1})V_{\lambda}(x^{0})\\
\geq&\big(\frac{\partial f}{\partial
u}(u(x^{0}),v(x^{0}))-a_{1}\big)U_{\lambda}(x^{0})+u^{r_{1}}_{\lambda}(x^{0})
\eta_{1}^{k_{1}-1}V_{\lambda}(x^{0})\\
\geq&\big(u^{r_{1}-1}(x^{0})v^{k_{1}}(x^{0})-a_{1}\big)U_{\lambda}(x^{0})+u^{r_{1}}(x^{0})
v^{k_{1}-1}(x^{0})V_{\lambda}(x^{0}),
\end{aligned}
\end{equation}
where $\xi_{1}\in(u_{\lambda}(x^{0}),\ u(x^{0}))$, $\eta_{1}\in(v_{\lambda}(x^{0}),\
v(x^{0}))$.\par
Similarly, we can get
\begin{equation}\label{4.8}
F^{2}_{s_{2},m}v_{\lambda}(x^{1})-F^{2}_{s_{2},m}v(x^{1})
\geq u^{r_{2}-1}(x^{1})v^{k_{2}}(x^{1})U_{\lambda}(x^{1})
+\big(u^{r_{2}}(x^{1})v^{k_{2}-1}(x^{1})-a_{2}\big)V_{\lambda}(x^{1}).\\
\end{equation}
Let
\begin{equation}\label{4.88}
\begin{aligned}
 c_{11}(x)&=a_{1}-u^{r_{1}-1}(x)v^{k_{1}}(x),\ \ \
 c_{22}(x)=a_{2}-u^{r_{2}}(x)v^{k_{2}-1}(x),\\
 c_{12}(x)&=-u^{r_{1}}(x)v^{k_{1}-1}(x)<0,\ \ c_{21}(x)=-u^{r_{2}-1}(x)v^{k_{2}}(x)<0.
 \end{aligned}
\end{equation}
From the assumption \textit{(v)} and the notation \eqref{1-111}, we know that for $|x|$
sufficiently large,
\begin{equation}\label{4444}
\begin{aligned}
&c_{11}(x)\sim a_{1}-\frac{1}{|x|^{\mathcal{B}_{1}}e^{\alpha m(r_{1}+k_{1}-1)|x|}},\\
&c_{12}(x)\sim \frac{1}{|x|^{\mathcal{B}_{1}+(\tau_{1}-\tau_{2})}e^{\alpha
m(r_{1}+k_{1}-1)|x|}},\\
&c_{21}(x)\sim \frac{1}{|x|^{ \mathcal{B}_{2}}e^{\alpha m(r_{2}+k_{2}-1)|x|}},\\
&c_{22}(x)\sim a_{2}-\frac{1}{|x|^{\mathcal{B}_{2}+(\tau_{1}-\tau_{2})}e^{\alpha
m(r_{2}+k_{2}-1)|x|}}.
\end{aligned}
\end{equation}
 Note that $a_{i}>-m^{2s_{i}}\ (i=1,2)$, we have
\begin{equation}\label{41}
\liminf_{x\in\Sigma_{\lambda},|x|\rightarrow+\infty}\big(m^{2s_{1}}+c_{11}(x)\big)
=\liminf_{x\in\Sigma_{\lambda},|x|\rightarrow+\infty}
\big(m^{2s_{1}}+a_{1}-\frac{1}{|x|^{\mathcal{B}_{1}}e^{\alpha
m(r_{1}+k_{1}-1)|x|}}\big)\geq0
\end{equation}
and
\begin{equation}\label{42}
\liminf_{x\in\Sigma_{\lambda},|x|\rightarrow+\infty}\big(m^{2s_{2}}+c_{22}(x)\big)
=\liminf_{x\in\Sigma_{\lambda},|x|\rightarrow+\infty}
\big(m^{2s_{2}}+ a_{2}-\frac{1}{|x|^{\mathcal{B}_{2}+(\tau_{1}-\tau_{2})}e^{\alpha
m(r_{2}+k_{2}-1)|x|}}\big)\geq0.
\end{equation}\par
 Thus, we can deduce from the Theorem \ref{thm2} that $x^{0}$ and $x^{1}$ are the minimum
 points of $U_{\lambda}(x)$ and $V_{\lambda}(x)$, respectively. Then there exists a constant
 $R_{0}>0$ such that
\begin{equation}\label{444}
|x^{0}|\leq R_{0}\ \mathrm{or}\ |x^{1}|\leq R_{0}.
\end{equation}
Now for $\lambda\leq-R_{0}$, we must have
$$U_{\lambda}(x)\geq0\ \mathrm{or}\ V_{\lambda}(x)\geq0,\ x\in\Sigma_{\lambda}.$$
Without loss of generality, we assume that
\begin{equation}\label{4.9}
V_{\lambda}(x)\geq0,\ x\in\Sigma_{\lambda}.
\end{equation}
We want to show that
\begin{equation}\label{4-001}
 U_{\lambda}(x)\geq0,\ x\in\Sigma_{\lambda}.
\end{equation}\par

 If \eqref{4-001} is violated, then there exists $x^{0}\in\Sigma_{\lambda}$ such that
$$U_{\lambda}(x^{0})=\min_{\Sigma_{\lambda}}\ U_{\lambda}(x)<0.$$
Combining \eqref{4.2} and \eqref{4.4} leads to a contradiction,
 which is ensured by \eqref{1-3} and \eqref{1-111}. This indicates \eqref{4-001} holds.\par
  Hence, \eqref{4.1} is true, which provides a starting point to move the plane
  $T_{\lambda}$. This completes step 1.\par
 \textit{\bf{Step 2}.} Step 1 provides a starting point, from which we can move the plane
 $T_{\lambda}$ to the right along the $x_{1}-$direction as long as \eqref{4.1} holds to its
 limiting position. More precisely, let
$$\lambda_{0}:=\sup\{\lambda\ |\ U_{\mu}(x)\geq0,\ V_{\mu}(x)\geq0,\ x\in\Sigma_{\mu},\
\mu\leq\lambda\},$$
then the behavior of $u$ and $v$ at infinity guarantee $\lambda_{0}<\infty$.\par
Next, we show that $u$ and $v$ are symmetric about the limiting plane $T_{\lambda_{0}}$,
that is
\begin{equation}\label{4-9}
U_{\lambda_{0}}(x)=V_{\lambda_{0}}(x)\equiv0,\ x\in\Sigma_{\lambda_{0}}.
\end{equation}
To prove \eqref{4-9}, we first prove the following proposition.
\begin{prop}\label{prop1}
If $U_{\lambda_{0}}(x)\geq0,\ V_{\lambda_{0}}(x)\geq0,\ x\in\Sigma_{\lambda_{0}}$, then
\begin{equation}\label{4.11}
U_{\lambda_{0}}(x),\ V_{\lambda_{0}}(x)>0,\ x\in\Sigma_{\lambda_{0}},
\end{equation}
or
\begin{equation}\label{4.10}
U_{\lambda_{0}}(x)=V_{\lambda_{0}}(x)\equiv0,\ x\in\mathbb{R}^{n}.
\end{equation}
\end{prop}
\begin{proof}
If \eqref{4.11} is violated.
Without loss of generality, we assume that there exists $\hat{x}\in\Sigma_{\lambda_{0}}$
such that
$$U_{\lambda_{0}}(\hat{x})=\min_{\Sigma_{\lambda_{0}}}\ U_{\lambda_{0}}(x)=0,$$
we want to show that
\begin{equation}\label{4-01}
U_{\lambda_{0}}(x)\equiv0,\ x\in\Sigma_{\lambda_{0}}.
\end{equation}
If not, on the one hand, by \eqref{2.16} we have
\begin{equation}\label{4-10}
F^{1}_{s_{1},m}u_{\lambda_{0}}(\hat{x})-F^{1}_{s_{1},m}u(\hat{x})=I_1(\hat{x})<0.
\end{equation}
On the other hand,
\begin{equation}\label{4-11}
\begin{aligned}
&F^{1}_{s_{1},m}u_{\lambda_{0}}(\hat{x})-F^{1}_{s_{1},m}u(\hat{x})\\
=&f(u_{\lambda_{0}}(\hat{x}),v_{\lambda_{0}}(\hat{x}))-f(u(\hat{x}),
v(\hat{x}))-a_{1}U_{\lambda_{0}}(\hat{x})\\
=&f(u(\hat{x}),v_{\lambda_{0}}(\hat{x}))-f(u(\hat{x}),v(\hat{x}))\\
=&\frac{\partial f}{\partial v}(u(\hat{x}),\eta_{3})V_{\lambda_{0}}(\hat{x})
\geq 0,
\end{aligned}
\end{equation}
where $\eta_{3}\in(v(\hat{x}),\ v_{\lambda_{0}}(\hat{x}))$, which is contradictive with
\eqref{4-10}. Thus, \eqref{4-01} holds.\par
It follows from the antisymmetry of $U_{\lambda}$ that
\begin{equation}\label{412}
U_{\lambda_{0}}(x)\equiv0,\ x\in\mathbb{R}^{n}.
\end{equation}
Combining \eqref{4-10}, \eqref{4-11} and \eqref{412}, for any $x\in\mathbb{R}^{n}$, we can
deduce that
$$0=F^{1}_{s_{1},m}u_{\lambda_{0}}(x)-F^{1}_{s_{1},m}u(x)=\frac{\partial f}{\partial
v}(u(x),\eta)V_{\lambda_{0}}(x),$$
where $\eta\in(v(x),v_{\lambda}(x))$. Thus,
$$V_{\lambda_{0}}(x)\equiv0,\ x\in\mathbb{R}^{n},$$
which is ensured by \textit{(i)} in Theorem \ref{thm1.1}. Therefore, if \eqref{4.11} is not
true, \eqref{4.10} must be true.\par
If \eqref{4.10} is violated, then we only have the case that
$$U_{\lambda_{0}}(x),\ V_{\lambda_{0}}(x)>0,\ x\in\Sigma_{\lambda_{0}}.$$\par
The proof is completed.
\end{proof}

Next, we prove that if \eqref{4-9} does not hold, the plane can still move further in this
case. To be more rigorous, there exists a constant $\varepsilon>0$ such that
\begin{equation}\label{4.12}
U_{\lambda}(x),\ V_{\lambda}(x)\geq0,\ x\in\Sigma_{\lambda},
\end{equation}
for any $\lambda\in(\lambda_{0},\lambda_{0}+\varepsilon)$. This is a contradiction with the
definition of $\lambda_{0}$. Then \eqref{4-9} must be true. We now turn our attention to
prove \eqref{4.12}.\par
If \eqref{4-9} is violated. Applying the Proposition \ref{prop1}, we can get
\begin{equation}\label{4-02}
 U_{\lambda_{0}}(x),\ V_{\lambda_{0}}(x)>0,\ x\in\Sigma_{\lambda_{0}},
\end{equation}
then there exists a constant $C_{\delta}>0$ such that
$$U_{\lambda_{0}}(x),\ V_{\lambda_{0}}(x)\geq C_{\delta}>0,\
x\in\overline{\Sigma_{\lambda_{0}-\delta}\cap B_{R_{0}}(0)},$$
where $R_{0}$ is defined in Step 1. By the continuity of $U_{\lambda}(x)$ and
$V_{\lambda}(x)$ with respect to $\lambda$, there exists a constant $\varepsilon>0$ such
that
\begin{equation}\label{4-00}
U_{\lambda}(x),\ V_{\lambda}(x)\geq0,\ x\in\overline{\Sigma_{\lambda_{0}-\delta}\cap
B_{R_{0}}(0)},
\end{equation}
for any $\lambda\in(\lambda_{0},\lambda_{0}+\varepsilon)$. From Theorem \ref{thm2}, we know
that if
$$U_{\lambda}(x^{0})=\underset{\Sigma_{\lambda}}{\min}\ U_{\lambda}(x)<0\ \mathrm{and}\
V_{\lambda}(x^{1})=\underset{\Sigma_{\lambda}}{\min}\ V_{\lambda}(x)<0,$$
then \eqref{444} holds.
Without loss of generality, we can assume that $|x_{0}|\leq R_{0}$. Thus, we obtain
\begin{equation*}
x^{0}\in(\Sigma_{\lambda}\backslash\Sigma_{\lambda_{0}-\delta})\cap B_{R_{0}}(0).
\end{equation*}\par
Next, we show that
\begin{equation}\label{4-000}
x^{1}\in(\Sigma_{\lambda}\backslash\Sigma_{\lambda_{0}-\delta})\cap B_{R_{0}}(0).
\end{equation}\par
If \eqref{4-000} is violated, then $x^{1}\in \Sigma_{\lambda}\cap B_{R_{0}}^{c}(0)$, on the
basis of \eqref{3.8}, \eqref{4.8}, \eqref{4.88} and \eqref{4444}, we have
\begin{equation}\label{4.14}
\begin{aligned}
\frac{CV_{\lambda}(x^{1})}
{|x^{1}|^{\mathcal{A}_{2}}
e^{(4+\alpha\beta_{2}) m|x^{1}|}} +m^{2s_{2}}V_{\lambda}(x^{1})
\geq&F^{2}_{s_{2},m}v_{\lambda}(x^{1})-F^{2}_{s_{2},m}v(x^{1})\\
\geq&u^{r_{2}-1}(x^{1})v^{k_{2}}(x^{1})U_{\lambda}(x^{1})+\big(u^{r_{2}}(x^{1})v^{k_{2}-1}(x^{1})
-a_{2}\big)V_{\lambda}(x^{1})\\
=&-c_{21}(x^{1})U_{\lambda}(x^{1})-c_{22}(x^{1})V_{\lambda}(x^{1})\\
\geq&\frac{C}{|x^{1}|^{\mathcal{B}_{2}}e^{\alpha
m(r_{2}+k_{2}-1)|x^{1}|}}U_{\lambda}(x^{1})-c_{22}(x^{1})V_{\lambda}(x^{1})\\
\geq&\frac{C}{|x^{1}|^{\mathcal{B}_{2}}e^{\alpha
m(r_{2}+k_{2}-1)|x^{1}|}}U_{\lambda}(x^{0})+m^{2s_{2}}V_{\lambda}(x^{1}).
\end{aligned}
\end{equation}
It follows from \eqref{4.14} that
\begin{equation}\label{4.144}
V_{\lambda}(x^{1})\geq\frac{C|x^{1}|^{\mathcal{A}_{2}}
e^{(4+\alpha\beta_{2}) m|x^{1}|}}{|x^{1}|^{\mathcal{B}_{2}}e^{\alpha
m(r_{2}+k_{2}-1)|x^{1}|}}U_{\lambda}(x^{0}).
\end{equation}
At the same time, according to \eqref{2.11} and \eqref{4.7}, we obtain
\begin{equation}\label{4.15}
\begin{aligned}
-Cd_{x^{0}}+m^{2s_{1}}U_{\lambda}(x^{0})\geq&F^{1}_{s_{1},m}u_{\lambda}(x^{0})-F^{1}_{s_{1},m}
u(x^{0})\\
=&\frac{\partial f}{\partial u}(\xi_{1},v(x^{0}))U_{\lambda}(x^{0})+\frac{\partial
f}{\partial v}(u_{\lambda}(x^{0}),\eta_{1} )V_{\lambda}(x^{0})-a_{1}U_{\lambda}(x^{0})\\
\geq&\frac{\partial f}{\partial u}(\xi_{1},v(x^{0}))U_{\lambda}(x^{0})+\frac{\partial
f}{\partial v}(u_{\lambda}(x^{0}),\eta_{1})V_{\lambda}(x^{0})+m^{2s_{1}}U_{\lambda}(x^{0}),
\end{aligned}
\end{equation}
for sufficiently small $\delta$, $\varepsilon$ and large $R_{0}$, where
$\xi_{1}\in(u_{\lambda}(x^{0}), u(x^{0}))$ and $\eta_{1}\in(v_{\lambda}(x^{0}),
v(x^{0}))$.\par

Hence, utilizing \eqref{2.14}, the above inequalities \eqref{4.15} and \textit{(i)} in
Theorem \ref{thm1.1}, we have
%\begin{equation}
\begin{align}\label{4.16}
1\leq&-\frac{C}{d_{x^{0}}}\big[\frac{\partial f}{\partial
u}(\xi_{1},v(x^{0}))U_{\lambda}(x^{0})+
\frac{\partial f}{\partial v}(u_{\lambda}(x^{0}),\eta_{1})V_{\lambda}(x^{0})\big]\nonumber\\
\leq&-\frac{C}{d_{x^{0}}}\big[\frac{\partial f}{\partial
u}(\xi_{1},v(x^{0}))U_{\lambda}(x^{0})+
\frac{\partial f}{\partial v}(u_{\lambda}(x^{0}),\eta_{1})V_{\lambda}(x^{1})\big]\nonumber\\
\leq&-\frac{C}{d_{x^{0}}}\big[\frac{\partial f}{\partial
u}(\xi_{1},v(x^{0}))U_{\lambda}(x^{0})+
\frac{|x^{1}|^{\mathcal{A}_{2}}
e^{(4+\alpha\beta_{2})m |x^{1}|}}{|x^{1}|^{\mathcal{B}_{2}}e^{\alpha m(r_{2}+k_{2}-1)
|x^{1}|}}\frac{\partial f}{\partial
v}(u_{\lambda}(x^{0}),\eta_{1})U_{\lambda}(x^{0})\big]\nonumber\\
=&-\frac{C}{d_{x^{0}}}U_{\lambda}(x^{0})\big[\frac{\partial f}{\partial
u}(\xi_{1},v(x^{0}))+
\frac{|x^{1}|^{\mathcal{A}_{2}}
e^{(4+\alpha\beta_{2}) m|x^{1}|}}{|x^{1}|^{\mathcal{B}_{2}}e^{\alpha m
(r_{2}+k_{2}-1)|x^{1}|}}\frac{\partial f}{\partial
v}(u_{\lambda}(x^{0}),\eta_{1})\big]\nonumber\\
\leq&-Co(1)\big[\frac{\partial f}{\partial u}(\xi_{1},v(x^{0}))+
\frac{|x^{1}|^{\mathcal{A}_{2}}
e^{(4+\alpha\beta_{2}) m|x^{1}|}}{|x^{1}|^{\mathcal{B}_{2}}e^{\alpha m
(r_{2}+k_{2}-1)|x^{1}|}}\frac{\partial f}{\partial v}(u_{\lambda}(x^{0}),\eta_{1})\big],
\end{align}
%\end{equation}
for sufficiently small $\delta$, $\varepsilon$ and large $R_{0}$. Note that
$$\frac{\partial f}{\partial u}(\xi_{1},v(x^{0}))+
\frac{|x^{1}|^{\mathcal{A}_{2}}
e^{(4+\alpha\beta_{2}) m|x^{1}|}}{|x^{1}|^{\mathcal{B}_{2}}e^{\alpha
m(r_{2}+k_{2}-1)|x^{1}|}}
\frac{\partial f}{\partial v}(u_{\lambda}(x^{0}),\eta_{1})$$
is bounded, which is ensured by \eqref{1-3}, \eqref{1-111}, $|x^{1}|>R_{0}$,
$x^{0}\in(\Sigma_{\lambda}\backslash\Sigma_{\lambda_{0}-\delta})\cap B_{R_{0}}(0)$ and
$f\in C^{1}$. Hence, \eqref{4.16} cannot be true for sufficiently small $\delta$ and
$\varepsilon$. Then we deduces that \eqref{4-000} holds.\par
Through the whole process discussed above, we deduce that
\begin{equation*}
\left\{
\begin{aligned}
&F^{1}_{s_{1},m}u_{\lambda}(x^{0})-F^{1}_{s_{1},m}u(x^{0})+\big(a_{1}-u^{r_{1}-1}(x^{0})v^{k_{1}}
(x^{0})\big)U_{\lambda}(x^{0})-u^{r_{1}}(x^{0})v^{k_{1}-1}(x^{0})V_{\lambda}(x^{0})\geq0,\\
&F^{2}_{s_{2},m}v_{\lambda}(x^{1})-F^{2}_{s_{2},m}v(x^{1})-u^{r_{2}-1}(x^{1})v^{k_{2}}(x^{1})
U_{\lambda}(x^{1})
+\big(a_{2}-u^{r_{2}}(x^{1})v^{k_{2}-1}(x^{1})\big)V_{\lambda}(x^{1})\geq0.
\end{aligned}
\right.
\end{equation*}
 By the virtue of the Theorem \ref{thm1}, we can conclude that
$$U_{\lambda}(x),\ V_{\lambda}(x)\geq0,\
x\in(\Sigma_{\lambda}\backslash\Sigma_{\lambda_{0}-\delta})\cap B_{R_{0}}(0),$$
for sufficiently small $\delta$ and $\varepsilon$, which combines with \eqref{4-00}, it is
easy to obtain
\begin{equation}\label{4-03}
U_{\lambda}(x),\ V_{\lambda}(x)\geq0,\ x\in\Sigma_{\lambda}\cap B_{R_{0}}(0).
\end{equation}
Applying the Theorem \ref{thm2}, we can deduce that
\begin{equation}\label{4-04}
U_{\lambda}(x),\ V_{\lambda}(x)\geq0,\ x\in\Sigma_{\lambda}\backslash B_{R_{0}}(0).
\end{equation}
By combining \eqref{4-03} and \eqref{4-04}, we can conclude that
$$U_{\lambda}(x),\ V_{\lambda}(x)\geq0,\ x\in\Sigma_{\lambda},$$
for any $\lambda\in(\lambda_{0},\lambda_{0}+\varepsilon)$. This is a contradiction with the
definition of $\lambda_{0}$, which means our assumption is not valid.\par
Hence, it can be generalized that
$$U_{\lambda_{0}}(x)=V_{\lambda_{0}}(x)\equiv0,\ x\in\Sigma_{\lambda_{0}},$$
by the above procedure. Since the $x_{1}-$direction is arbitrarily chosen, it can be
concluded that the positive solution pair $u$ and $v$ must be radially symmetric and
monotone decreasing with respect to some point in $\mathbb{R}^{n}$. This completes the proof
of the Theorem \ref{thm1.1}.
\end{proof}

\section{Monotonicity and Liouville theorem}
In this section, as an application of the Theorem \ref{thm1}, the Theorem \ref{thm2} and the
direct method of moving planes, we will prove the monotonicity in the unbounded parabolic
domain $\Omega$ \eqref{1-1-1} and the Liouville theorem in the half-space for system
\eqref{0.1}, respectively.
\subsection{\textit{\bf{Proof of Theorem \ref{thm1.4}}}}
\begin{proof}
Start moving the plane $T_{\lambda}$ from $x_{n}=0$ along the direction of increasing
$x_{n}$. We will divide the proof process into two steps.\par
\textit{\bf{Step 1}.} We show that, for $\lambda>0$ sufficiently closing to $0$,
\begin{equation}\label{7-1}
U_{\lambda}(x),\ V_{\lambda}(x)\geq0,\ x\in\hat{{\Omega}}_{\lambda},
\end{equation}
where $\hat{{\Omega}}_{\lambda}:=\{x\in\Omega\ |\ 0<x_{n}<\lambda\}$ and
$x^{\lambda}:=(x_{1},x_{2},\cdots,x_{n-1},2\lambda-x_{n}).$\par
By a direct calculation, we have
$$F^{1}_{s_{1},m}u_{\lambda}(x)-F^{1}_{s_{1},m}u(x)+c_{11}(x)U_{\lambda}(x)+c_{12}(x)V_{\lambda}(x)
=0,$$
and
$$F^{2}_{s_{2},m}v_{\lambda}(x)-F^{2}_{s_{2},m}v(x)+c_{21}(x)U_{\lambda}(x)+c_{22}(x)V_{\lambda}(x)
=0,$$
where
$$c_{11}(x)=a_{1}(x')-\frac{f(u_{\lambda}(x),v_{\lambda}(x))-f(u(x),v_{\lambda}(x))}
{u_{\lambda}(x)-u(x)},$$
$$0>c_{12}(x)=-\frac{f(u(x),v_{\lambda}(x))-f(u(x),v(x))}{v_{\lambda}(x)-v(x)},$$
$$0>c_{21}(x)=-\frac{g(u_{\lambda}(x),v_{\lambda}(x))-g(u(x),v_{\lambda}(x))}{u_{\lambda}(x)-u(x)},$$
and
$$c_{22}(x)=a_{2}(x')-\frac{g(u(x),v_{\lambda}(x))-g(u(x),v(x))}{v_{\lambda}(x)-v(x)},$$
for $U_{\lambda}(x),V_{\lambda}(x)\neq0$. By the virtue of the assumptions in Theorem
\ref{thm1.4}, we can see that the conditions of Theorem \ref{thm1} are satisfied, and apply
ing Theorem \ref{thm1} to deduce that \eqref{7-1} holds.\par
\textit{\bf{Step 2}.} Inequality \eqref{7-1} provides a starting point. As long as
inequality \eqref{7-1} holds, we move the plane $\hat{T}_{\lambda}:=\{x\in\Omega\ |\
x_{n}=\lambda\ \mathrm{for}\ \lambda\in \mathbb{R}_{+}\}$ in the direction of increasing
$x_{n}$ until it reaches its limiting position. Define
$$\lambda_{0}:=\sup\{\lambda>0\ |\ U_{\mu}(x)\geq0,\ V_{\mu}(x)\geq0,\
x\in\hat{\Omega}_{\mu},\ \mu\leq\lambda\}.$$
We show that
\begin{equation}\label{7-2}
\lambda_{0}=+\infty.
\end{equation}\par
Otherwise, if $\lambda_{0}<+\infty$, we claim that
\begin{equation}\label{7-3}
U_{\lambda_{0}}(x)=V_{\lambda_{0}}(x)\equiv0,\ x\in\hat{\Omega}_{\lambda_{0}}.
\end{equation}
It follows from the definition of $\lambda_{0}$ that
$$U_{\lambda_{0}}(x),\ V_{\lambda_{0}}(x)\geq0,\ x\in\hat{\Omega}_{\lambda_{0}}.$$
In analogy with the proof of Proposition \ref{prop1}, we can derive either
\eqref{7-3}
or
\begin{equation}\label{7-4}
U_{\lambda_{0}}(x),\ V_{\lambda_{0}}(x)>0,\ x\in\hat{\Omega}_{\lambda_{0}}.
\end{equation}\par
If \eqref{7-4} holds, then we can prove that $\hat{T}_{\lambda}$ can continue to move such
that \eqref{7-1}  is satisfied. More precisely, there exists a constant $\varepsilon>0$ such
that
\begin{equation}\label{777}
U_{\lambda}(x),\ V_{\lambda}(x)\geq 0,\ x\in\hat{\Omega}_{\lambda},
\end{equation}
for any $\lambda\in(\lambda_{0},\lambda_{0}+\varepsilon)$. It follows from \eqref{7-4} that
there exists a constant $C_{\delta}>0$ such that
$$U_{\lambda_{0}}(x),\ V_{\lambda_{0}}(x)\geq C_{\delta}>0,\
x\in\hat{\Omega}_{\lambda_{0}-\delta},$$
for any $0<\delta<\lambda_{0}$. By the continuity of $U_{\lambda}(x)$ and $V_{\lambda}(x)$
with respect to $\lambda$, there exists a constant $\varepsilon>0$ such that
\begin{equation}\label{7-00}
U_{\lambda}(x),\ V_{\lambda}(x)\geq 0,\ x\in\hat{\Omega}_{\lambda_{0}-\delta}
\end{equation}
for any $\lambda\in(\lambda_{0},\lambda_{0}+\varepsilon)$. Since
$\hat{\Omega}_{\lambda}\backslash\hat{\Omega}_{\lambda_{0}-\delta}$ is a narrow region for
sufficiently small $\delta$ and $\varepsilon$, then by the Theorem \ref{thm1}, we can deduce
that
\begin{equation}\label{7-001}
U_{\lambda}(x),\ V_{\lambda}(x)\geq 0,\
x\in\hat{\Omega}_{\lambda}\backslash\hat{\Omega}_{\lambda_{0}-\delta}.
\end{equation}
Combining \eqref{7-00} and \eqref{7-001}, we can conclude that \eqref{777} holds.
 This is a contradiction with the definition of $\lambda_{0}$. Hence, the aforementioned
 contradiction concludes that \eqref{7-3} holds.\par
We mention that \eqref{7-3} implies
$$u(x_{1},x_{2},\cdots,x_{n-1},2\lambda_{0})=u(x_{1},x_{2},\cdots,x_{n-1},0)=0,$$
and
$$v(x_{1},x_{2},\cdots,x_{n-1},2\lambda_{0})=v(x_{1},x_{2},\cdots,x_{n-1},0)=0.$$
This is a contradiction with the fact that $u,v>0$ on $\Omega$, then \eqref{7-2} holds,
which implies $u$ and $v$ are strictly increasing with respect to the $x_{n}-$direction. The
proof of Theorem \ref{thm1.4} is completed.
\end{proof}

\subsection{\textit{\bf{Proof of Theorem \ref{thm1.3}}.} }
%In this subsection, we shall prove the Liouville theorem to system \eqref{0.1} on
%alf-space $\mathbb{R}^{n}_{+}$.
Before starting the proof, we first present the proposition that will be used in the proof.
\begin{prop}\label{prop2}
If $u$ and $v$ are a pair of nonnegative solutions to \eqref{1-10}, and $f$ and $g$ satisfy
the condition in Theorem \ref{thm1.3}, then
\begin{equation}\label{6-1}
u(x),v(x)>0,\ x\in\mathbb{R}^{n}_{+}
\end{equation}
or
\begin{equation}\label{6-2}
u(x)=v(x)\equiv0,\ x\in\mathbb{R}^{n}_{+}.
\end{equation}
\end{prop}
\begin{proof}
If \eqref{6-1} is violated, without loss of generality, we assume that there exists
$\hat{x}\in\mathbb{R}^{n}_{+}$ such that
$$u(\hat{x})=\min_{\mathbb{R}^{n}_{+}}u(x)=0,$$
we want to show that
\begin{equation}\label{6-3}
u(x)\equiv0,\ x\in\mathbb{R}^{n}_{+}.
\end{equation}
If not, on the one hand,
\begin{equation}\label{6-4}
\begin{aligned}
F^{1}_{s_{1},m}u(\hat{x})
=&C_{1}P.V.\int_{\mathbb{R}^{n}}F_{1}(u(\hat{x})-u(y))\frac{\mathcal{K}_{\frac{n}{2}+s_{1}}
(m|\hat{x}-y|)
}{|\hat{x}-y|^{\frac{n}{2}+s_{1}}}dy+m^{2s_{1}}u(\hat{x})\\
=&-C_{1}\int_{\mathbb{R}^{n}_{+}}F_{1}(u(y))\frac{\mathcal{K}_{\frac{n}{2}+s_{1}}(m|\hat{x}-y|)}
{|\hat{x}-y|^{\frac{n}{2}+s_{1}}}dy\\
<&0.
\end{aligned}
\end{equation}
On the other hand,
\begin{equation}\label{6-5}
F^{1}_{s_{1},m}u(\hat{x})=f(u(\hat{x}),v(\hat{x}))-a_{1}(x')u(\hat{x})=f(0,v(\hat{x}))\geq
f(0,0)=0,
\end{equation}
which is contradictive with \eqref{6-4}. Thus, \eqref{6-3} holds.\par

As a consequence of \eqref{6-3}, \eqref{6-4} and \eqref{6-5}, we have
$$0=F^{1}_{s_{1},m}u(x)=f(0,v(x)),\ x\in\mathbb{R}^{n}_{+}.$$
Further, it can be obtained that
$$v(x)\equiv0,\ x\in\mathbb{R}^{n}_{+},$$
which is guaranteed by \eqref{1-5} and \eqref{1-01}. Therefore, \eqref{6-2} holds.\par
If we assume that $v(\hat{x})=0$, through a discussion similar to the above, we can also
obtain that \eqref{6-2} holds.\par
From the above proof process, we can know that if there is a point on $\mathbb{R}^{n}_{+}$
such that either $u$ or $v$ is equal to 0, then both $u$ and $v$ are equal to 0 on
$\mathbb{R}^{n}_{+}$. Therefore, if \eqref{6-1} does not hold, \eqref{6-2} must hold.
\end{proof}

  Now we carry on the direct method of moving planes on the solution $u$ and $v$ along
  $x_{n}-$direction, and divide the proof process into two steps.\par
\begin{proof}
  By proposition \ref{prop2}, we have for $x\in\mathbb{R}^{n}_{+},$
$$u(x),v(x)>0\ \
\mathrm{or}\ \
u(x)=v(x)\equiv0.$$
Hence in the following, we may assume that
\begin{equation}\label{888}
u(x),v(x)>0\ \mathrm{in}\ \mathbb{R}^{n}_{+}.
\end{equation}\par
  \textit{\bf{Step 1}.} We show that, for $\lambda>0$ sufficiently closing to $0$,
\begin{equation}\label{6-01}
U_{\lambda}(x),\ V_{\lambda}(x)\geq0,\ x\in\Sigma'_{\lambda},
\end{equation}
where $\Sigma'_{\lambda}:=\{x\in\mathbb{R}^{n}_{+}\ |\ 0<x_{n}<\lambda\}$ and
$x^{\lambda}:=(x_{1},x_{2},\cdots,x_{n-1},2\lambda-x_{n}).$\par
It follows from \eqref{1-02} and \eqref{888} that
\begin{equation}\label{6-13}
\mathop{\underline{\lim}}_{|x|\rightarrow\infty}U_{\lambda}(x)
=\mathop{\underline{\lim}}_{|x|\rightarrow\infty}V_{\lambda}(x)\geq0.
\end{equation}
 By the virtue of the assumptions in Theorem \ref{thm1.3}, it can be seen that the
 conditions in Theorem \ref{thm1} are satisfied. By applying the narrow region principle
 Theorem \ref{thm1}, we can conclude that \eqref{6-01} holds because $\Sigma'_{\lambda}$ is
 a narrow region for $\lambda>0$ sufficiently closing to $0$.\par
\textit{\bf{Step 2}.} Inequality \eqref{6-01} provides a starting point, from which we can
moving the plane $T'_{\lambda}:=\{x\in\mathbb{R}^{n}_{+}\ |\ x_{n}=\lambda\ \mathrm{for}\
\lambda>0\}$ as long as inequality \eqref{6-01} holds. Let
$$\lambda_{0}:=\sup\{\lambda>0\ |\ U_{\mu}(x)\geq0,\ V_{\mu}(x)\geq0,\ x\in\Sigma'_{\mu},\
\mu\leq\lambda\}.$$
Next, we show that
\begin{equation}\label{6-03}
\lambda_{0}=+\infty.
\end{equation}\par
Otherwise, if $\lambda_{0}<+\infty$, combining \eqref{6-13} with the similar argument as in
the proof of \eqref{7-3}, we can obtain
$$U_{\lambda_{0}}(x)=V_{\lambda_{0}}(x)\equiv0,\ x\in\Sigma'_{\lambda_{0}}.$$
It reveals that
$$u(x_{1},x_{2},\cdots,x_{n-1},2\lambda_{0})=u(x_{1},x_{2},\cdots,x_{n-1},0)=0$$
and
$$v(x_{1},x_{2},\cdots,x_{n-1},2\lambda_{0})=v(x_{1},x_{2},\cdots,x_{n-1},0)=0.$$
This is impossible, because we assume that $u(x),v(x)>0$ in $\mathbb{R}^{n}_{+}$.\par
Therefore, \eqref{6-03} must be valid. Consequently, the solution $u(x)$ and $v(x)$ are
monotone increasing with respect to $x_{n}-$direction. This contradicts with the
\eqref{1-02}, then $u(x),v(x)\equiv0$ in $\mathbb{R}^{n}_{+}$. This completes the proof of
Theorem \ref{thm1.3}.\\
\end{proof}

\noindent\textbf{Acknowledgements}\\

%The second author is supported by Key Projects of the Natural Science Foundation of
%Henan Province (No. 252300421303). The third author is supported by the National Science Foundation of China (No. 12271254; No. 12141104).\\

\noindent\textbf{Data Availability Statement}\\

 Not applicable.\\

\noindent\textbf{Conflicts of Interest}\\

 No conflict of interest.

\bibliographystyle{unsrt}

\end{sloppypar}
\end{document}